\documentclass[reqno,11pt]{amsart}

\usepackage[T1]{fontenc}
\usepackage{lmodern}
\usepackage{silence}
\usepackage{microtype}

\usepackage[margin=1in,headheight=14pt]{geometry}
\usepackage{fancyhdr}

\usepackage{amsmath,amssymb,amsthm}
\usepackage{mathtools}
\usepackage{mathrsfs}
\usepackage{braket}
\usepackage{esdiff}

\usepackage{enumitem}
\usepackage{array}
\usepackage{csquotes}
\usepackage{dirtytalk}
\usepackage{caption}
\usepackage{appendix}

\usepackage[
  backend=biber,
  style=numeric,
  sorting=nyt,          
  giveninits=true,      
  maxbibnames=99,       
  doi=false, url=false, isbn=false, eprint=false
]{biblatex}
\DeclareNameAlias{sortname}{given-family}
\DeclareNameAlias{default}{given-family}

\AtBeginBibliography{%
  }
\DeclareDelimFormat[bib]{finalnamedelim}{%
  \ifnumgreater{\value{liststop}}{2}{\finalandcomma}{}%
  \addspace\textsc{\bibstring{and}}\space}

\DeclareFieldFormat*{title}{\mkbibemph{#1\isdot}}
\DeclareFieldFormat{journaltitle}{#1\isdot}
\DeclareFieldFormat{booktitle}{#1\isdot}
\DeclareFieldFormat{edition}{%
  \ifinteger{#1}
    {\mkbibordedition{#1}}
    {\MakeLowercase{#1}}%
  ~\bibstring{edition}}

\renewbibmacro*{in:}{%
  \ifentrytype{article}{}{\printtext{\bibstring{in}\addspace}}}

\renewbibmacro*{journal+issuetitle}{%
  \usebibmacro{journal}%
  \setunit*{\addcomma\space}%
  \printfield{volume}%
  \setunit*{\addspace}%
  \printtext[parens]{\printdate}%
  \newunit}

\renewbibmacro*{publisher+location+date}{%
  \printlist{publisher}%
  \setunit*{\addcomma\space}%
  \printlist{location}%
  \setunit*{\addcomma\space}%
  \printdate
  \newunit}

\DeclareSourcemap{
  \maps[datatype=bibtex]{
    \map{
      \pertype{book}
      \pertype{phdthesis}
      \step[fieldsource=note, fieldtarget=addendum]
    }
  }
}

\AtEveryBibitem{\ifentrytype{book}{\clearfield{pages}}{}}

\makeatletter
\renewbibmacro*{author}{%
  \ifboolexpr{test \ifuseauthor and not test {\ifnameundef{author}}}
    {\iffieldequals{fullhash}{\bbx@lasthash}
       {\printtext{\rule[0.5ex]{3em}{0.4pt}}}
       {\printnames{author}}%
     \savefield{fullhash}{\bbx@lasthash}}
    {\global\undef\bbx@lasthash}}
\AtBeginBibliography{\global\undef\bbx@lasthash}
\makeatother

\usepackage[hidelinks]{hyperref}
\usepackage[capitalise,nameinlink]{cleveref}

\newcommand{\R}{\mathbb{R}}

\newcommand{\abs}[1]{\left\lvert{#1}\right\rvert}

\newcommand{\norm}[1]{\left\lVert{#1}\right\rVert}

\newcommand\restr[2]{{%
  \left.\kern-\nulldelimiterspace%
  #1%
  \vphantom{\big|}%
  \right|_{#2}%
  }}

\newcommand{\Om}{\Omega}
\newcommand{\qo}{Q_{\Omega}}
\newcommand{\iqo}{\iint_{\qo}}
\newcommand{\hsqo}{H^s(\qo)}

\newcommand{\gl}{\gamma^{\lambda}}
\newcommand{\uls}{u^{\lambda}_s}
\newcommand{\wls}{w^{\lambda}_s}

\newcommand{\F}{\mathcal{F}}

\newcommand{\A}{\mathbb{A}}
\newcommand{\BA}{\mathcal{B}_{\A}}
\newcommand{\BO}{\mathcal{B}^{\Om}}
\newcommand{\BD}{\mathcal{B}^{\Om_{\delta}}}

\makeatletter
\let\old@th@plain\th@plain
\def\th@plain{\old@th@plain\thm@headpunct{}}%
\makeatother

\theoremstyle{plain}
\newtheorem{thm}{Theorem}[section]
\newtheorem{lemma}[thm]{Lemma}
\newtheorem{prop}[thm]{Proposition}
\newtheorem{cor}[thm]{Corollary}

\theoremstyle{definition}
\newtheorem{defn}[thm]{Definition}

\newtheorem{exmp}[thm]{Example}

\newtheorem{remark}[thm]{Remark}

\theoremstyle{remark}

\crefname{thm}{Theorem}{Theorems}
\crefname{lemma}{Lemma}{Lemmas}
\crefname{prop}{Proposition}{Propositions}
\crefname{cor}{Corollary}{Corollaries}
\crefname{claim}{Claim}{Claims}
\crefname{defn}{Definition}{Definitions}
\crefname{conj}{Conjecture}{Conjectures}
\crefname{exmp}{Example}{Examples}
\crefname{prob}{Problem}{Problems}
\crefname{remark}{Remark}{Remarks}

\title{Nonlocal-to-local asymptotics of the Cahn--Hilliard equation with nonlocal Neumann boundary conditions}
\author{Beatrice Balzarotti, Alberto Fanizza}
\date{}

\begin{document}

\begin{abstract}
We investigate the asymptotic behavior, as $s\to1^-$, of the weak solutions of a nonlocal
Cahn--Hilliard system, endowed with nonlocal Neumann boundary conditions.
We assume that the diffusion of the order parameter is driven by an integro-differential operator whose interaction kernel is comparable to that of the fractional Laplacian $(-\Delta)^s$ and satisfies a uniform continuity condition with respect to translations, but is not required to be either translation or rotation invariant. We assume the potential to be the sum of a convex, possibly nonsmooth, part and of a smooth part with Lipschitz derivative. With this choice, the regular, the logarithmic and the double-obstacle potentials are included. 
We prove that, as $s\to1^-$, the weak solutions converge to the weak solution of an anisotropic local Cahn--Hilliard system, driven by the diffusion operator $-\operatorname{div}(\mathbb A(x)\nabla\,\cdot\,)$ and endowed with homogeneous conormal boundary conditions, where $\mathbb A$ is determined by the kernels.
Moreover, for the fractional Laplacian, we show that the convergence holds with rate $1-s$ in $C([0,T];[H^1(\Omega)]')$ and in $L^2(0,T;L^2(\Omega))$, provided the limit solution
belongs to $L^2(0,T;H^3(\Omega))$. 
\end{abstract}

\maketitle

\section{Introduction}
\label{sec:intro}
The aim of the present paper is to investigate the asymptotic behavior, as $s\to1^-$, of weak solutions to a nonlocal, possibly anisotropic, spatially inhomogeneous Cahn--Hilliard system, endowed with nonlocal Neumann boundary conditions. Namely, for a bounded domain $\Omega\subset\R^N$, a final time $T>0$ and $s\in(0,1)$, we consider the problem
\begin{equation}
    \label{main_prob}
    \begin{cases}
        \ \partial_t u_s - \Delta w_s = 0 & \text{in } \Omega \times (0,T), \\
        \ w_s =\mathcal L_{J_s} u_s + F'(u_s) & \text{in } \Omega \times (0,T), \\
        \ \partial_n w_s = 0 & \text{on } \partial \Omega \times (0,T), \\
        \ \mathcal N_{J_s} u_s=0 & \text{in } \Omega^c \times (0,T), \\
        \ u_s(\cdot,0)=u_0 & \text{in } \Omega.
    \end{cases}
\end{equation}
Here $\mathcal L_{J_s}$ is the integro-differential operator
\begin{equation*}
    \mathcal L_{J_s}u(x):=\mathrm{p.v.}\int_{\R^N}\big(u(x)-u(y)\big)J_s(x,y)\,dy,\quad x\in\Omega,
\end{equation*}
where the interaction kernel $J_s\colon\{(x,y)\in\R^N\times\R^N  \ | \ x\neq y\}\to[0,+\infty)$ is symmetric and comparable, from above and from below, to the kernel $C(N,s)|x-y|^{-N-2s}$ of the fractional Laplacian. Classical homogeneous Neumann boundary conditions are imposed on the chemical potential $w_s$, while the order parameter $u_s$ satisfies the nonlocal Neumann condition $\mathcal N_{J_s}u_s=0$ in $\Omega^c$. In particular, following Dipierro, Ros-Oton, Valdinoci \cite{DIP_ROS_VAL_2017} and Foghem \cite{FOG_2020}, we set
\begin{equation}
    \label{eq:nonlocalneumannbc}
    \mathcal N_{J_s}u(y):=\int_\Omega\big(u(y)-u(x)\big)J_s(x,y)\,dx,\quad y\in\Omega^c.
\end{equation}
For $J_s(x,y)=C(N,s)|x-y|^{-N-2s}$, $\mathcal L_{J_s}$ is the fractional Laplacian $(-\Delta)^s$ and $\mathcal N_{J_s}$ is the nonlocal normal derivative $\mathcal N_s$ of \cite{DIP_ROS_VAL_2017}. As usual, $F$ denotes a double-well potential. The precise assumptions on $\Omega$, $J_s$, $F$ and $u_0$, as well as the functional setting, are collected in Section~\ref{sec:preliminaries}. 

For the case of the fractional Laplacian, the existence of weak solutions to \eqref{main_prob} follows from the results of Davoli, Gavioli and Lombardini in \cite{DAV_GAV_LOM_2024}. The same strategy yields existence for the more general kernels $J_s$ considered here (see Proposition~\ref{prop:wellposed-s}).

In Section \ref{sec:main-result}, we prove (see Theorem~\ref{thm:main_theorem}) that, as $s\to1^-$, the family of weak solutions of \eqref{main_prob} converges to a weak solution of the local, anisotropic Cahn--Hilliard system
\begin{equation}
    \label{loc-problem-A}
    \begin{cases}
        \ \partial_tu-\Delta w=0 & \text{in }\Omega\times(0,T),\\
        \ w=-\mathrm{div}(\mathbb A(x)\nabla u)+F'(u) & \text{in }\Omega\times(0,T),\\
        \ \partial_nw=0 & \text{on }\partial\Omega\times(0,T),\\
        \ \mathbb A\nabla u\cdot n=0 & \text{on }\partial\Omega\times(0,T),\\
        \ u(\cdot,0)=u_0 & \text{in }\Omega.
    \end{cases}
\end{equation}
Here $\mathbb A:\Om\to\R^{N\times N}$ denotes the matrix-valued map defined, for a.e.\ $x\in\Omega$, by
\begin{equation*}
    \mathbb A_{ij}(x):=\lim_{s\to1^-}\frac12\int_{B_\delta} h_ih_j\,J_s(x,x+h)\,dh,\quad i,j=1,\dots,N,
\end{equation*}
where the limit does not depend on $\delta>0$. Under our assumptions, $\mathbb A$ is symmetric, uniformly elliptic and, up to a set of measure zero, uniformly continuous (see Remark~\ref{rem:A-properties}).
For the fractional Laplacian, $\mathbb A$ is the identity matrix, and \eqref{loc-problem-A} is the classical Cahn--Hilliard system with homogeneous Neumann boundary conditions. We highlight that the convergence result established in Theorem \ref{thm:main_theorem} also provides the existence of a weak solution of system \eqref{loc-problem-A} for every such matrix field $\mathbb A$ (see Remark~\ref{rem:local-existence}).

The asymptotic behavior of nonlocal Cahn--Hilliard equations has attracted considerable attention in recent years. Nonlocal-to-local convergence for the Cahn--Hilliard equation was first proved by Melchionna, Ranetbauer, Scarpa and Trussardi \cite{MEL_RAN_SCA_TRU_2019} in the periodic setting and for regular potentials, and then by Davoli, Ranetbauer, Scarpa and Trussardi \cite{DAV_RAN_SCA_TRU_2020} for singular potentials. The case of Neumann boundary conditions was treated by Davoli, Scarpa and Trussardi, first in the presence of an additional viscosity term \cite{DAV_SCA_TRU_2021}, and then for $W^{1,1}$ kernels \cite{DAV_SCA_TRU_2021b}. Existence and nonlocal-to-local convergence of the degenerate (i.e., with possibly vanishing mobility) Cahn--Hilliard equation were investigated by Elbar and Skrzeczkowski in \cite{ELB_SKR_2023}. In \cite{ABE_HUR_2024}, Abels and Hurm proved, for $W^{1,1}$ kernels and classical Neumann boundary conditions, the convergence of weak solutions of the nonlocal problem to the strong solution of the local one, whenever the latter exists, together with a rate of convergence. In all these works, the nonlocal operators are of regional type, namely, they involve only interactions between pairs of points in $\Omega$ (or in the torus). For fractional kernels, the limit $s\to1^-$ of the Cahn--Hilliard system has been explicitly addressed in \cite[Theorem 3.7]{DAV_GAV_LOM_2024}, under homogeneous Dirichlet conditions $u_s=0$ in $\Omega^c$ and $w_s=0$ on $\partial\Omega$. The case of regional fractional kernels was also treated in a general framework in \cite{ABE_TER_2025}. 

The asymptotic behavior of the fractional Cahn--Hilliard system coupled with the nonlocal Neumann conditions of \cite{DIP_ROS_VAL_2017}, for which the existence theory at fixed $s$ is provided in \cite{DAV_GAV_LOM_2024}, has so far remained an open problem. In this paper we fill this gap. We include in our analysis interaction kernels which are not necessarily either translation or rotation invariant: translation invariance is replaced by a uniform continuity condition with respect to translations.

In Section~\ref{sec:rate} we restrict our attention to the fractional Laplacian and we prove that, if the solution of the limit problem belongs to $L^2(0,T;H^3(\Omega))$, the convergence holds with rate $1-s$ in $C([0,T];[H^1(\Omega)]') \cap L^2(0,T;L^2(\Omega))$ (Theorem~\ref{thm:rate} and Corollary~\ref{cor:rate-L2}). The proof follows the strategy of \cite{ABE_HUR_2024} (see also \cite{BUN_DTE_2026}): we compare $u_s$ with an extension $\bar u$ of the limit solution to $\R^N$ and derive a differential inequality for the error in $[H^1(\Omega)]'$. The error estimate combines two contributions. The interior error, i.e., the difference between $(-\Delta)^s$ and $-\Delta$ acting on the limit solution, is of order $1-s$ (Lemma~\ref{lem:interior}), and this order cannot be improved (Section~\ref{subsec:interior}). The main difficulty comes from the boundary terms produced by the nonlocal Neumann condition: since $\bar u$ does not satisfy $\mathcal N_s\bar u=0$, an integral over $\Omega^c$ involving $\mathcal N_s\bar u$ appears. Estimating this term directly, for instance in the weighted trace space $L^2(\Omega^c,\tau_s)$ of \cite{GRU_HEN_2024}, leads to the rate $\sqrt{1-s}$. We overcome this difficulty by also comparing $u_s$ with the Neumann extension $P_su$ of the limit solution, i.e., the extension of $u$ satisfying the nonlocal Neumann condition. The difference between the two extensions produces a term of order $1-s$ (and, in general, not smaller), which appears on both sides of the energy identity and cancels; the remaining boundary term is of order $1-s$ thanks to an unweighted $L^2$ estimate of $\mathcal N_s\bar u$ near $\Omega$ (Proposition~\ref{prop:Ns-L2}) and to the uniform $L^2$ boundedness of the Neumann extension (Lemma~\ref{lem:Ps-L2}). Whether the rate $1-s$ is optimal for the solutions, and not only for the interior consistency error, remains an open question.

\subsection*{The Cahn--Hilliard equation}
The Cahn--Hilliard equation was introduced in \cite{CAH_HIL_1958} to model spinodal decomposition in binary alloys, namely the spontaneous separation of a homogeneous mixture into two phases with different chemical composition and physical properties. Over the last decades, it has been extensively investigated and it has become a fundamental model in materials science, physics, biology and engineering (see, e.g., \cite{BAI_ELL_GAR_SPE_STU_1995,MIR_BOOK,NOV_2008,ODE_PRU_HAW_2013} and the references therein). In its classical form, the system reads as
\begin{equation*}
    \begin{cases}
        \ \partial_t u - \Delta w = 0 & \text{in } \Omega \times (0,T), \\
        \ w = - \Delta u + F'(u) & \text{in } \Omega \times (0,T),
    \end{cases}
\end{equation*}
where $\Omega$ is the region occupied by the material, the so-called order parameter $u$ represents the relative concentration of one of the two phases, $w$ is the corresponding chemical potential driving the evolution, and $F$ is a double-well potential. Typical choices for such potentials are the regular potential $F_{\mathrm{reg}}(r)=\frac14(r^2-1)^2$ and the Flory--Huggins logarithmic potential
\begin{equation*}
    F_{\log}(r)=\frac{\theta}{2}\big((1+r)\log(1+r)+(1-r)\log(1-r)\big)-\frac{\theta_c}{2}r^2,\quad r\in(-1,1),\quad0<\theta<\theta_c.
\end{equation*}
To include this potential in our analysis, we allow $F$ to be the sum of a convex, possibly nonsmooth, part and of a smooth part with Lipschitz derivative (see Section~\ref{subsec:assumption-potential}). This setting also includes the double-obstacle potential, which is the deep-quench limit of $F_{\log}$ \cite{BLO_ELL_1991}.  The Cahn--Hilliard system can be regarded as the $[H^1(\Omega)]'$-gradient flow of the Ginzburg--Landau free energy
\begin{equation*}
    \mathcal E_{\mathrm L}(u) := \frac{1}{2} \int_{\Omega} \abs{\nabla u}^2 dx + \int_{\Omega}  F(u)\,dx,
\end{equation*}
with the chemical potential $w$ being the first variation of $\mathcal E_{\mathrm L}$. The equation is usually complemented with homogeneous Neumann conditions $\partial_nu=\partial_nw=0$ on $\partial\Omega$. The boundary condition on $w$ yields the conservation of the total mass of the system, whereas the condition on $u$ is the natural boundary condition associated with the minimization of $\mathcal E_{\mathrm L}$ over $H^1(\Omega)$. Geometrically, it corresponds to a diffuse interface meeting the boundary of the container at a ninety-degree angle (see, e.g., \cite{MIR_BOOK}). The literature on the classical Cahn--Hilliard equation is extremely wide, and we mention \cite{BLO_ELL_1991,MIR_BOOK,NOV_1998,NOV_2008,WU_2022} and the references therein for a more detailed treatment.

\subsection*{The nonlocal model}
In \cite{GIA_LEB_97}, Giacomin and Lebowitz rigorously derived a nonlocal Cahn--Hilliard equation as the hydrodynamic limit of a lattice gas evolving via a nearest-neighbor exchange process with long-range interactions. The resulting equation is the gradient flow of a nonlocal Ginzburg--Landau energy, in which the Dirichlet integral is replaced by a double integral of the squared increments of $u$ weighted by an interaction kernel \cite[(3.6)]{GIA_LEB_97}. Since then, the nonlocal Cahn--Hilliard equation has been thoroughly investigated (see \cite{GAL_GIO_GRA_2017} and the references therein), also in view of its applications to biological models \cite{GER_CHA_2008,LEE_2001,SZY_ROD_LAC_CHA_2009}. 

In the present paper we consider the nonlocal energy
\begin{equation*}
    \mathcal E_s(u) = \frac14\iint_{\qo}\big(u(x)-u(y)\big)^2J_s(x,y)\,dx\,dy + \int_{\Omega}  F(u)\,dx,\quad \qo:= \R^{2N} \setminus \big( \Omega^c \times \Omega^c \big),
\end{equation*}
of which \eqref{main_prob} is the $[H^1(\Omega)]'$-gradient flow.  The integration domain $\qo$ consists of all pairs of points of which at least one lies in $\Omega$. Hence, $\mathcal E_s$ accounts for two kinds of interactions: those between points of the material, which are the only ones retained by the regional energies on $\Omega\times\Omega$ considered in \cite{DAV_SCA_TRU_2021,DAV_SCA_TRU_2021b,ABE_HUR_2024,ABE_TER_2025}, and those between the material and its surroundings.

Energies of this form are considered in several nonlocal problems. They are the natural variational setting for nonlocal Dirichlet problems \cite{FEL_KAS_VOI_2015,SER_VAL_2013}; they appear in the theory of nonlocal minimal surfaces through the nonlocal perimeter functionals \cite{CAF_ROQ_SAV_2010}; their sharp-interface limit in nonlocal phase transitions is investigated via $\Gamma$-convergence in \cite{SAV_VAL_2012}. These energies are naturally associated with nonlocal Neumann conditions \cite{DIP_PRO_VAL_2023,DIP_ROS_VAL_2017,FOG_KAS_2024,FOG_2020,GRU_HEN_2024}, which were first used for the Cahn--Hilliard equation in \cite{DAV_GAV_LOM_2024}. Indeed, the stationarity of $\mathcal E_s$ with respect to variations supported in $\Omega^c$ yields the condition $\mathcal N_{J_s}u=0$ in $\Omega^c$. Moreover, the integral over $\qo$, suitably normalized, converges to the Dirichlet integral over $\Omega$ as $s\to1^-$ (see \cite{FOG_2020} and Proposition~\ref{prop:key_tool}). The nonlocal Neumann condition has a natural probabilistic interpretation \cite{DIP_ROS_VAL_2017}: it describes a particle moving according to a Lévy flight which, whenever it exits $\Omega$, is immediately brought back into $\Omega$ according to the same jump distribution.

\section{Preliminaries and assumptions}
\label{sec:preliminaries}

Throughout the paper, $\Omega \subset \mathbb{R}^N$, $N\in\{2,3\}$, denotes an open, bounded and connected set with boundary $\partial \Om$ of class $C^2$. This regularity is required by the existence theory of \cite{DAV_GAV_LOM_2024} for nonlocal Neumann conditions (see Section~\ref{sec:main-result}); in Section~\ref{sec:rate} we shall further assume $\partial\Omega$ of class $C^{2,1}$. We denote its complement by $\Omega^c:=\R^N\setminus\Omega$, and its $N$-dimensional Lebesgue measure by $\abs{\Omega}$. 

For convenience, we set
\begin{equation*}
    \qo:= \R^{2N} \setminus (\Om^c \times \Om^c),
\end{equation*}
namely the set of pairs $(x,y)\in\R^N\times\R^N$ such that at least one of the two points belongs to $\Omega$. 

For $v \in L^1(\Omega)$ we denote its mean value by
\begin{equation*}
    m(v):= \frac{1}{\abs{\Omega}} \int_{\Omega} v \,dx,
\end{equation*}
and we use the same notation $m(v^*):=\abs{\Omega}^{-1}\braket{v^*,1}_{[H^1(\Omega)]'}$ for $v^*\in[H^1(\Om)]'$ as well. 

Here, $L^2(\Omega)$ is identified with a subspace of $[H^1(\Omega)]'$ through 
\begin{equation*}
    \braket{v,\varphi}_{[H^1(\Omega)]'}:=\int_\Omega v\varphi\,dx, \quad \text{for } v \in L^2(\Omega), \  \varphi \in H^1(\Omega).
\end{equation*} 
Finally, we set 
\begin{align*}
    H^1_\perp(\Om)&:=\{v\in H^1(\Om) \ | \ m(v)=0\}, \\ 
    [H^1(\Om)]'_\perp &:=\{v^*\in [H^1(\Om)]'  \ | \  m(v^*)=0 \} \cong [H^1_\perp(\Omega)]'.
\end{align*}

\subsection{The fractional kernel and the spaces \texorpdfstring{$H^s(\qo)$}{Hs(qo)}}
\label{subsec:frac-kernel}
For $s\in(0,1)$ we denote by
\begin{equation}
\label{eq:nu_s}
    \nu_s(h):=C(N,s)\,|h|^{-N-2s},\quad h\in\R^N\setminus\{0\},
\end{equation}
the kernel of the fractional Laplacian, where the normalization constant is given by
\begin{equation*}
    C(N,s)=\left(\int_{\R^N}\frac{1-\cos\zeta_1}{|\zeta|^{N+2s}}\,d\zeta\right)^{-1}.
\end{equation*}
 Recall that the constant $C(N,s)$ vanishes linearly as $s\to1^-$.
\begin{lemma}[{\cite[Proposition 2.21]{FOG_2020}}]
\label{lem:CNs}
There exists a constant $c_N\ge1$, depending only on $N$, such that
\begin{equation*}
    \frac{1}{c_N}(1-s)\leq C(N,s)\leq c_N(1-s)\quad\text{for every } s\in \left[\tfrac12,1\right).
\end{equation*}
\end{lemma}
For measurable $u,v\colon\R^N\to\R$, we define the (unnormalized) bilinear form
\begin{equation*}
    [u,v]_{H^s(\qo)} :=  \iqo \frac{(u(x)-u(y))(v(x)-v(y))}{\abs{x-y}^{N+2s}}\, dx\, dy,
\end{equation*}
the associated quadratic form $[u]^2_{H^s(\qo)} := [u,u]_{H^s(\qo)}$, and the spaces
\begin{align*}
    H^s(\qo) &:= \left \{ u \colon \R^N \to \R \text{ measurable}\ | \ u \in L^2(\Omega), \ [u]_{H^s(\qo)}^2 < \infty  \right \}, \\
    H^s_{\perp}(Q_{\Omega}) &:=\{ v \in H^s(Q_{\Omega}) \ | \ m(v)=0\}.
\end{align*}
Both are separable Hilbert spaces when endowed with the inner product $(u,v)_{H^s(\qo)}:=(u,v)_{L^2(\Omega)} + [u,v]_{H^s(\qo)}$ (see \cite[Chapter 3]{FOG_2020}). 
\begin{remark} \label{rem:comp}
    The embedding $H^s(\qo)\hookrightarrow L^2(\Omega)$ is compact \cite[Theorem 3.10]{FOG_KAS_2024}, and $C^\infty_c(\R^N)$ is dense in $H^s(\qo)$ \cite[Theorem 3.70]{FOG_2020}. 
\end{remark} 

\subsection{The interaction kernels}
\label{subsec:kernels}
In this paper we consider a family of measurable interaction kernels
\begin{equation*}
    J_s\colon\{(x,y)\in\R^N\times\R^N  \ | \ x\neq y\}\to[0,+\infty),\quad s\in(0,1),
\end{equation*}
which satisfy the following assumptions.
\begin{enumerate}[label=\textup{(K\arabic*)}]
    \item \label{K1} \emph{Symmetry.} $J_s(x,y)=J_s(y,x)$ for every $x\neq y$ and every $s\in(0,1)$.
    \item \label{K2} \emph{Global ellipticity.} There exists a constant $\Lambda\ge1$ such that
    \begin{equation*}
        \Lambda^{-1}\nu_s(x-y)\le J_s(x,y)\le\Lambda\,\nu_s(x-y)\quad\text{for every }x\neq y\text{ and every }s\in(0,1).
    \end{equation*}
    \item \label{K3} \emph{Existence of the limit matrix.} For a.e.\ $x\in\R^N$ and every $\delta>0$ the limit
    \begin{equation}
    \label{eq:def-A}
        \mathbb A_{ij}(x):=\lim_{s\to1^-}\frac12\int_{B_\delta}h_ih_j\,J_s(x,x+h)\,dh,\quad i,j=1,\dots,N,
    \end{equation}
    exists.
        \item \label{K4} \emph{Uniform continuity.} There exists a nondecreasing function $\varpi \colon [0,\infty) \to [0,\infty)$ with $\varpi(r) \to 0 \text{ as } r \to 0^+$ such that
    \begin{equation*}
        \abs{J_s(x+z,y+z)-J_s(x,y)} \leq \varpi(\abs{z}) \nu_s(x-y),
    \end{equation*}
    for every $s \in(0,1)$, $x \neq y$, $z \in \R^N$.
\end{enumerate}

Notice that the kernels $J_s$ are not required to be either translation invariant or radial.

\begin{remark}[Properties of the limit matrix]
\label{rem:A-properties}
The following properties of $\mathbb A$ are proved in \cite[Remark 2.36 and Proposition 2.38]{FOG_2020}:
\begin{itemize}
    \item[(a)] The matrix $\mathbb A(x)$ does not depend on the choice of $\delta$;
    \item[(b)] $\mathbb A(x)$ is symmetric and, by \ref{K2},
        \begin{equation}
            \Lambda^{-1}|\xi|^2\le \mathbb A(x)\xi\cdot\xi\le\Lambda|\xi|^2 \quad\text{for a.e.\ }x \in \R^N \text{ and every }\xi\in\mathbb R^N;
        \end{equation}
    \item[(c)] $x\mapsto\mathbb A(x)$ is measurable.
\end{itemize}
Moreover, \ref{K4} implies that $\mathbb A$ coincides a.e.\ with a uniformly continuous matrix field.
\end{remark}

\begin{exmp}
\label{ex:kernels}
The following families satisfy \ref{K1}--\ref{K4}:
\begin{enumerate}[label=(\roman*)]
    \item The fractional kernel $J_s(x,y)=\nu_s(x-y)$ satisfies \ref{K1}--\ref{K4} with $\Lambda=1$, $\varpi=0$ and $\mathbb A\equiv\mathrm{Id}$.
    \item Let $a:\mathbb{R}^N\times\mathbb{R}^N\to[\Lambda^{-1},\Lambda]$ be measurable and symmetric. Assume that $a(x,x+h)\to a(x,x)$ as $h\to0$, for every $x\in\mathbb{R}^N$, and that, for some function $\varpi$ as in \ref{K4},
    \begin{equation*}
        |a(x+z,y+z)-a(x,y)|\le\varpi(|z|)\quad \text{for every }x,y,z\in\mathbb{R}^N.
    \end{equation*}
    Then $J_s(x,y):=a(x,y)\,\nu_s(x-y)$ satisfies \ref{K1}--\ref{K4} with $\mathbb{A}(x)=a(x,x)\mathrm{Id}$.
    \item Let $M\in\R^{N\times N}$ be invertible and $J_s(x,y):=\nu_s(M(x-y))$. Then \ref{K1}--\ref{K4} hold with $\Lambda=\max\{\|M\|,\|M^{-1}\|\}^{N+2}$, $\varpi=0$ and $\mathbb A\equiv|\det M|^{-1}(M^TM)^{-1}$, which is a constant, in general nondiagonal, matrix.
\end{enumerate}
\end{exmp}

\begin{remark}[Attainable matrix fields]\label{rem:attainable}
Every measurable, symmetric matrix field $B:\Omega\to\mathbb R^{N\times N}$ satisfying
\[
\alpha^{-1}|\xi|^2\le B(x)\xi\cdot\xi\le\alpha|\xi|^2\quad\text{for a.e.\ } x\in\Omega \text{ and every } \xi\in\mathbb R^N,
\]
for some $\alpha\ge1$, arises as the limit matrix \eqref{eq:def-A} of a family of kernels satisfying \ref{K1}--\ref{K3}. Together with Remark \ref{rem:A-properties}, this shows that the class of limit matrices \eqref{eq:def-A} coincides with the class of matrix fields in Definition \ref{def_local_weak_sol} below.

To see this, extend $B$ to $\R^N$ as a measurable, symmetric, $\alpha$-elliptic matrix field (for instance, by the identity outside $\Omega$), and set
\[
M:=c\,B^{-1/2},\quad c:=(\det B)^{\frac{1}{2(N+2)}},\quad
J_s(x,y):=\frac12\Big[\nu_s\big(M(x)(x-y)\big)+\nu_s\big(M(y)(x-y)\big)\Big].
\]
Since the eigenvalues of $B$ lie in $[\alpha^{-1},\alpha]$, we have $\|M\|,\|M^{-1}\|\le\alpha$. Hence, $J_s$ is measurable, symmetric, and satisfies \ref{K2} with $\Lambda=\alpha^{N+2}$.

We now verify \ref{K3}. First, by the mean value theorem, for all matrices $M_1,M_2$ with $\|M_i\|,\|M_i^{-1}\|\le\alpha$ we have
\begin{equation}\label{eq:nu-lip}
|\nu_s(M_1h)-\nu_s(M_2h)|\le C\,|M_1-M_2|\,\nu_s(h)\quad\text{for every } h\neq0,
\end{equation}
with $C$ depending only on $N$ and $\alpha$. Second, set $\rho_s(h):=|h|^2\nu_s(h)=C(N,s)|h|^{2-N-2s}$. By Lemma~\ref{lem:CNs}, $\int_{B_\delta}\rho_s\le C$ uniformly in $s\in[\tfrac12,1)$, and $\int_{B_\delta\setminus B_r}\rho_s\to0$ as $s\to1^-$ for every $r\in(0,\delta)$. Third, the map $B\mapsto cB^{-1/2}$ is Lipschitz on the compact set of symmetric $\alpha$-elliptic matrices. Hence every Lebesgue point of $B$ is a Lebesgue point of $M$.

Let $x\in\R^N$ be a Lebesgue point of $B$, and fix $\delta>0$. Since $\nu_s$ is even,
\[
\frac12\int_{B_\delta}h_ih_j\,J_s(x,x+h)\,dh
=\frac14\int_{B_\delta}h_ih_j\,\nu_s\big(M(x)h\big)\,dh+\frac14\int_{B_\delta}h_ih_j\,\nu_s\big(M(x+h)h\big)\,dh.
\]
By Example \ref{ex:kernels} (iii), applied with the constant matrix $M(x)$, the first term converges to
\[
\tfrac12|\det M(x)|^{-1}\big(M(x)^TM(x)\big)^{-1}=\tfrac12\,c(x)^{-(N+2)}\big(\det B(x)\big)^{1/2}B(x)=\tfrac12 B(x).
\]
By \eqref{eq:nu-lip}, the second term differs from the first by at most
\[
C\int_{B_\delta}\rho_s(h)\,|M(x+h)-M(x)|\,dh.
\]
For $r\in(0,\delta)$, split this integral over $B_r$ and $B_\delta\setminus B_r$. On $B_\delta\setminus B_r$ we use $|M(x+h)-M(x)|\le2\alpha$, and the contribution vanishes as $s\to1^-$. On $B_r$, since $\rho_s$ is radially nonincreasing, the layer-cake formula gives
\[
\int_{B_r}\rho_s(h)\,|M(x+h)-M(x)|\,dh\le\bigg(\sup_{0<\varrho\le r}\frac{1}{|B_\varrho|}\int_{B_\varrho(x)}|M(y)-M(x)|\,dy\bigg)\int_{B_r}\rho_s\le C\,\varepsilon_x(r),
\]
where $\varepsilon_x(r)\to0$ as $r\to0$, because $x$ is a Lebesgue point of $M$. Letting first $s\to1^-$ and then $r\to0$, the second term also converges to $\frac12B(x)$. Hence the limit in \ref{K3} exists and equals $B(x)$ at every Lebesgue point of $B$, i.e., for a.e.\ $x\in\R^N$.
 If $B$ is uniformly continuous, this extension can be chosen uniformly continuous as well. Then $M$ is uniformly continuous, and \eqref{eq:nu-lip} shows that $J_s$ also satisfies \ref{K4}. Hence, by Remark~\ref{rem:local-existence}, problem \eqref{loc-problem-A} admits a weak solution for every uniformly continuous, symmetric and uniformly elliptic $\mathbb A$.
\end{remark}

For measurable $u,v\colon\R^N\to\R$, we define the bilinear form
\begin{equation}
\label{eq:def-BJ}
    \mathcal B_{J_s}(u,v):=\frac12\iqo\big(u(x)-u(y)\big)\big(v(x)-v(y)\big)J_s(x,y)\,dx\,dy,\quad\mathcal B_{J_s}(u):=\mathcal B_{J_s}(u,u),
\end{equation}
and the operators
\begin{equation}
\label{eq:def-LN}
    \begin{aligned}
    \mathcal L_{J_s}u(x)&:=\mathrm{p.v.}\int_{\R^N}\big(u(x)-u(y)\big)J_s(x,y)\,dy, && x\in\Omega,\\
    \mathcal N_{J_s}u(y)&:=\int_\Omega\big(u(y)-u(x)\big)J_s(x,y)\,dx, && y\in\Omega^c.
    \end{aligned}
\end{equation}
For the fractional kernel we write $\mathcal B_s:=\mathcal B_{\nu_s}$, so that 
\begin{equation*}
    \mathcal B_s(u,v)=\frac{C(N,s)}2[u,v]_{H^s(\qo)}, \quad \mathcal L_{\nu_s}=(-\Delta)^s
\end{equation*}
and $\mathcal N_{\nu_s}=\mathcal N_s$ is the nonlocal normal derivative of \cite{DIP_ROS_VAL_2017}. 

\begin{remark}
    By assumption \ref{K2} we have
\begin{equation}
\label{eq:K2-forms}
    \Lambda^{-1}\,\mathcal B_s(u)\le\mathcal B_{J_s}(u)\le\Lambda\,\mathcal B_s(u)\quad\text{for every measurable }u\colon\R^N\to\R.
\end{equation}
In particular, for every fixed $s$, the space $H^s(\qo)$ coincides with the space of measurable functions $u$ such that $u\in L^2(\Omega)$ and $\mathcal B_{J_s}(u)<\infty$, and the norm $(\|\cdot\|^2_{L^2(\Omega)}+\mathcal B_{J_s}(\cdot))^{1/2}$ is equivalent to $\|\cdot\|_{H^s(\qo)}$. Hence, all the properties of $H^s(\qo)$ recalled in Section~\ref{subsec:frac-kernel} hold for this norm as well.
\end{remark}

Let $F\colon\R\to (-\infty,+\infty]$ be a potential (see Section~\ref{subsec:assumption-potential} for the precise assumptions). The nonlocal Ginzburg--Landau energy associated with the kernel $J_s$ is the functional $\mathcal{E}_s \colon H^s(\qo) \to \R\cup\{+\infty\}$ defined by
\begin{equation}
\label{eq:energy-Es}
    \mathcal{E}_s(v) := \frac{1}{2} \mathcal B_{J_s}(v) + \int_{\Omega}F(v(x))\,dx=\frac14\iqo\big(v(x)-v(y)\big)^2J_s(x,y)\,dx\,dy+\int_{\Omega}F(v(x))\,dx. 
\end{equation}
For the fractional kernel, 
\begin{equation*}
    \mathcal E_s(v)=\frac{C(N,s)}{4}[v]^2_{H^s(\qo)}+\int_\Omega F(v)\,dx.
\end{equation*} 

\subsection{Nonlocal Neumann boundary conditions}
\label{subsec:neumann}
Nonlocal Neumann boundary conditions were introduced by Dipierro, Ros-Oton and Valdinoci in \cite{DIP_ROS_VAL_2017} as an analogue of the classical Neumann boundary conditions for the fractional Poisson equation.

The operator $\mathcal N_{J_s}$ in \eqref{eq:nonlocalneumannbc} is the analogue of the nonlocal normal derivative of \cite{DIP_ROS_VAL_2017} for the kernel $J_s$, and it satisfies the following integration-by-parts formula.

\begin{prop}[Nonlocal Gauss--Green formula]
\label{prop:gauss-green}
Let $u,v\in H^s(\qo)$ with $\mathcal L_{J_s}u\in L^2(\Omega)$. Then
\begin{equation}
\label{eq:gauss-green}
    \int_{\Omega} \mathcal L_{J_s} u(x)\, v(x)\, dx +\int_{\Omega^c} \mathcal{N}_{J_s}u(y)\, v(y)\, dy= \mathcal B_{J_s}(u,v).
\end{equation}
\end{prop}
This formula is stated in \cite[Proposition 5.3]{GRU_HEN_2024} for kernels satisfying \ref{K1}--\ref{K2}; see also \cite[Theorem 4.9]{FOG_2020} for translation-invariant kernels and \cite[Lemma 3.3]{DIP_ROS_VAL_2017} for the fractional kernel and smooth functions.

Notice that, for every $u\in H^s(Q_\Omega)$, if $\mathcal N_{J_s}u=0$ a.e.\ in $\Omega^c$, then the values of $u$ in $\Omega^c$ are determined by those in $\Omega$, that is,
\begin{equation}
u(y)=\Big(\int_\Omega J_s(x,y)\,dx\Big)^{-1}\int_\Omega u(x)\,J_s(x,y)\,dx \quad\text{for a.e.\ } y\in\Omega^c.\label{eq:neumann-values}
\end{equation}
Given a function $\varphi\in L^2(\Omega)$, we denote by $P_{J_s}\varphi$ the \emph{Neumann extension} of $\varphi$, namely
\begin{equation}
\label{eq:neumann-ext}
    P_{J_s}\varphi(y):=
\begin{cases}
    \varphi(y) & \text{for } y \in\Omega, \\
    \Big(\int_\Omega J_s(x,y)\,dx\Big)^{-1}\int_\Omega\varphi(x)\,J_s(x,y)\,dx & \text{for }y\in\Omega^c\setminus\partial\Omega,
\end{cases}
\end{equation}
which is well defined since, by \ref{K2}, $0<\int_\Omega J_s(x,y)\,dx<\infty$ for every $y\in\Omega^c\setminus\partial\Omega$. By construction, $\mathcal N_{J_s}(P_{J_s}\varphi)=0$ in $\Omega^c\setminus\partial\Omega$.

\begin{lemma}
\label{lem:neumann-ext}
Let $\varphi\in L^2(\Omega)$, and let $v\colon\R^N\to\R$ be measurable with $v=\varphi$ a.e.\ in $\Omega$. Then $\mathcal B_{J_s}(P_{J_s}\varphi)\le\mathcal B_{J_s}(v)$.
\end{lemma}
\begin{proof}
By symmetry (see \ref{K1}), 
\begin{equation*}
    \mathcal B_{J_s}(v)=\frac12\iint_{\Omega\times\Omega}(\varphi(x)-\varphi(y))^2J_s\,dx\,dy+\int_{\Omega^c}g_y(v(y))\,dy, 
\end{equation*}
where $g_y(r):=\int_\Omega(\varphi(x)-r)^2J_s(x,y)\,dx$.  

For a.e.\ $y\in\Omega^c$ the function $g_y(r)=a(y)\,r^2-2\,b(y)\,r+c(y)$ is a quadratic polynomial, with $a(y)=\int_\Omega J_s(x,y)\,dx>0$ and $b(y)=\int_\Omega\varphi(x)J_s(x,y)\,dx$, so that its minimum point is $r=b(y)/a(y)=P_{J_s}\varphi(y)$.
Hence $g_y(P_{J_s}\varphi(y))\le g_y(v(y))$ for a.e.\ $y\in\Omega^c$, and the claim follows.
\end{proof}

\subsection{Assumptions on the potential and on the initial datum}
\label{subsec:assumption-potential}
We assume that, up to an additive constant, the potential $F$ can be written as the sum $F= \Gamma + \Pi$, where
\begin{itemize}
    \item $\Gamma \colon \R \to [0,+\infty]$ is a proper, convex and lower semicontinuous function with $\Gamma(0)=0$, so that its subdifferential $\gamma:=\partial \Gamma$ is a maximal monotone graph with $0 \in \gamma(0)$. We denote its domain by $D(\gamma)$.
    \item $\Pi(r):=\int^r_0\pi(\rho)\, d\rho$ for a $C_{\pi}$-Lipschitz continuous function $\pi \colon \R \to \R$ with $\pi(0)=0$. In particular, $|\Pi(r)|\le\frac{C_\pi}{2}r^2$ for every $r\in\R$. 
\end{itemize}
Furthermore, we assume that
\begin{equation} \label{grow_cond}
    F(r) \geq -a_1 \abs{r}^2 - a_2 \quad \text{for every } r \in \R, \ \text{ for some } a_1, a_2 \geq 0 \text{ with } a_1<\frac{1}{4\,C_{P,\Lambda}},
\end{equation}
where $C_{P,\Lambda}$ is the constant of the Poincaré inequality \eqref{eq:poinc-general} below, which only depends on $N$, $\Omega$ and $\Lambda$ (cf.\ \cite[Remark 2.22]{DAV_GAV_LOM_2024}). 

As for the initial datum, we assume that
\begin{equation*}
    u_0 \in H^1(\Omega),\quad \Gamma(u_0) \in L^1(\Omega), \quad m(u_0) \in \mathrm{int}\, D (\gamma),
\end{equation*}
(see \cite[Remarks 4.6, 4.12]{DAV_GAV_LOM_2024} for comments on these assumptions). Since the energy $\mathcal{E}_s$ and the space $H^s(Q_\Omega)$ involve functions defined on $\mathbb{R}^N$, we extend $u_0$ to $\Omega^c$ by its Neumann extension \eqref{eq:neumann-ext}. We set
\begin{equation} \label{def:u_0_bar}
        \tilde{u}_0:=P_{J_s}u_0,
\end{equation}
without indicating the dependence on $s$. We stress that the exterior values of the initial datum play no role in the evolution, since the exterior values of the solution are determined, for a.e.\ $t>0$, by the nonlocal Neumann condition; they only enter the energy estimates through $\mathcal E_s(\tilde u_0)$, which is bounded uniformly in $s$ (see Step 1 of the proof of Theorem~\ref{thm:main_theorem}).

\subsection{Auxiliary results}
\label{subsec:aux}
We collect here the tools which will be used in the proofs of Sections~\ref{sec:main-result}--\ref{sec:rate}.

\subsubsection{Nonlocal Poincaré inequality}
Several nonlocal Poincaré inequalities are available in the literature. We use the robust version in \cite[Corollary 5.51]{FOG_2020} (see also \cite{PON_2004}), since it makes the dependence on $s$ of the constant explicit.
\begin{prop} \label{prop:nonloc_poinc}
    There exist $s_*\in \left[\frac12,1\right)$ and $C_P = C_P(N,\Omega) > 0$ such that
    \begin{equation} \label{eq:nonloc_poin}
        \Vert v - m(v) \Vert^2_{L^2(\Omega)} \leq C_P(1-s) [v]^2_{H^s(Q_{\Omega})} \quad \text{for every } v \in H^s(Q_{\Omega})\text{ and every }s\in[s_*,1).
    \end{equation}
\end{prop}
Combining this proposition with \eqref{eq:K2-forms} and Lemma~\ref{lem:CNs}, we obtain the version we need for the kernels $J_s$.
\begin{cor} [Nonlocal Poincaré inequality]
\label{cor:poinc-general}
There exists a constant $C_{P,\Lambda}=C_{P,\Lambda}(N,\Omega,\Lambda)>0$ such that
\begin{equation}
\label{eq:poinc-general}
    \Vert v - m(v) \Vert^2_{L^2(\Omega)} \leq C_{P,\Lambda}\,\mathcal B_{J_s}(v)\quad \text{for every } v \in H^s(Q_{\Omega})\text{ and every }s\in[s_*,1).
\end{equation}
\end{cor}
\begin{proof}
By \eqref{eq:nonloc_poin}, Lemma~\ref{lem:CNs} and \eqref{eq:K2-forms},
\begin{equation*}
    \begin{split}
        \Vert v - m(v) \Vert^2_{L^2(\Omega)} &\le C_P(1-s)[v]^2_{H^s(\qo)}
        =\frac{2C_P(1-s)}{C(N,s)}\mathcal B_s(v) \le2c_NC_P\Lambda\,\mathcal B_{J_s}(v).
    \end{split}
\end{equation*}
\end{proof}

\subsubsection{A compactness result for $s \to 1^-$}
The next proposition is a compactness result which connects the nonlocal setting with the local, anisotropic one as $s\to1^-$, and it plays a central role in the proof of Theorem~\ref{thm:main_theorem}.
\begin{prop} \label{prop:key_tool}
Assume \textup{\ref{K1}--\ref{K4}}. Let $s_n\to1^-$ and let $u_n\in H^{s_n}(\qo)$ satisfy
\begin{equation*}
        \sup_{n} \big(\Vert u_n \Vert_{L^2(\Omega)}^2 + \mathcal B_{J_{s_n}}(u_n)\big) < \infty.
    \end{equation*}
Then there exist a subsequence (not relabeled) and $u\in H^1(\Om)$ such that
\begin{enumerate}
\item[(i)] $u_n\to u$ strongly in $L^2(\Om)$;
\item[(ii)] $\lim_{n\to\infty} \mathcal B_{J_{s_n}}(u_n,v)=\int_\Om\A\nabla u\cdot\nabla v \, dx$ for every $v\in H^1(\R^N)$.
\end{enumerate}
\end{prop}
For the sake of readability, we postpone the proof of this result to Appendix~\ref{app:proof_comp}.

\subsubsection{The operator $\mathcal{F}$} \label{sec:operator-F}
The operator $-\Delta$ with homogeneous Neumann boundary conditions is an isomorphism from $H^1_\perp(\Om)$ onto $[H^1(\Om)]'_\perp$, so that its inverse
\begin{equation*}
    \mathcal{F} \colon [H^1(\Om)]'_\perp\to H^1_\perp(\Om)
\end{equation*}
is well defined and bounded. More precisely, $\mathcal{F}$ assigns to every $v^* \in [H^1(\Om)]'_\perp$ the unique element $\mathcal{F}v^* \in H^1_\perp(\Omega)$ such that
\begin{equation} \label{def:inv_Lap}
    \int_{\Omega} \nabla \mathcal{F} v^* \cdot \nabla \varphi\,dx = \braket{v^*,\varphi}_{[H^1(\Omega)]'} \quad \text{ for every } \varphi \in H^1(\Omega).
\end{equation}
Therefore,
\begin{equation*}
    \langle u^*, \mathcal{F} v^* \rangle_{[H^1(\Omega)]'} = \langle v^*, \mathcal{F} u^* \rangle_{[H^1(\Omega)]'} = (\nabla \mathcal{F} u^*, \nabla \mathcal{F} v^*)_{L^2(\Omega)}
    \quad \text{for every } u^*, v^* \in [H^1(\Om)]'_\perp.
\end{equation*}
In particular, for $v\in\operatorname{dom}\mathcal F=[H^1(\Om)]'_\perp$, we can set
\begin{equation*}
    \|v\|_*:=\|\nabla\mathcal Fv\|_{L^2(\Omega)}=\braket{v,\mathcal Fv}^{1/2}.
\end{equation*}
By the Lax--Milgram lemma and the Poincaré--Wirtinger inequality, $\|\cdot\|_*$ is equivalent to the norm of $[H^1(\Omega)]'$ on $\operatorname{dom}\mathcal F$.

With this notation, the following chain rule holds:
\begin{equation} \label{chain_rule}
    \frac{d}{dt}\|v(t)\|^2_*=2\,\braket{\partial_tv(t),\mathcal Fv(t)}\quad\text{for a.e.\ }t\in(0,T),
\end{equation}
for every $v\in H^1(0,T;[H^1(\Omega)]')$ with $m(v(t))=0$.

Finally, we recall the inequality
\begin{equation} \label{last_ineq_inv_Lap}
    \norm{v}_{L^2(\Om)}^2 \leq \delta \norm{\nabla v}^2_{L^2(\Om)} + c_{\delta} \norm{v}_*^2 \quad \text{for every } v \in H^1_\perp(\Om),
\end{equation}
which holds for every $\delta>0$ and some constant $c_{\delta}$ depending on $\Om$.

\subsubsection{An Ehrling-type interpolation estimate}
The next lemma is the analogue, for the fractional kernel, of \cite[Lemma 4]{DAV_RAN_SCA_TRU_2020}. We include the proof for completeness.
\begin{lemma}
    \label{lem:ehrling}
    For every $\delta>0$ there are $C_\delta>0$ and $s_\delta\in(0,1)$ such that for every
    $s\in(s_\delta,1)$ and every $v\in\hsqo$,
    \[
    \|v\|^2_{L^2(\Omega)}\le\delta\,\mathcal B_s(v)+C_\delta\,\|v\|^2_{[H^1(\Omega)]'}.
    \]
\end{lemma}
\begin{proof}
    We argue by contradiction. Suppose that the claim is false for some $\delta_0>0$. Then there exist a sequence $s_n\to1^-$ and functions $v_n\in H^{s_n}(\qo)$ such that, for every $n\geq 1$, $\|v_n\|_{L^2(\Omega)}=1$ and
    \[
        \delta_0\,\mathcal B_{s_n}(v_n)+n\|v_n\|^2_{[H^1(\Omega)]'}<1.
    \]
    In particular $\mathcal B_{s_n}(v_n)\le\delta_0^{-1}$, which implies 
    \[
    (1-s_n)\iint_{\Omega\times\Omega}\frac{|v_n(x)-v_n(y)|^2}{|x-y|^{N+2s_n}}\,dx\,dy\le\frac{C}{\delta_0}.
    \]
    By \cite[Theorem 1.2]{PON_2004}, up to a subsequence, $v_n\to v$ strongly in $L^2(\Omega)$ for
    some $v\in L^2(\Omega)$ with $\|v\|_{L^2(\Omega)}=1$. On the other hand, for every $\phi\in H^1(\Omega)$,
    \[
    \left|\int_\Omega v_n\phi\,dx\right|\le\|v_n\|_{[H^1(\Omega)]'}\|\phi\|_{H^1(\Omega)}\le n^{-1/2}\|\phi\|_{H^1(\Omega)}\to0,
    \]
     which implies $v=0$, a contradiction.
\end{proof}

\subsubsection{The Yosida regularization}
We recall here some basic facts about the Yosida regularization of $\gamma$, which we use in Section~\ref{sec:main-result} to approximate problem \eqref{main_prob}. The approximating problems and the corresponding uniform estimates are collected in Appendix~\ref{app:approx}.
\begin{defn} \label{def:yosida}
    Let $\lambda \in (0,1)$. The \emph{resolvent} $J_{\lambda} \colon \R \to \R$ of $\gamma$ and the \emph{Yosida approximation} $\gamma^{\lambda} \colon \R \to \R$ of $\gamma$ are defined by
    \begin{equation*}
        J_{\lambda}(r) := (I + \lambda \gamma)^{-1} (r)\quad\text{and}\quad\gamma^{\lambda}(r) := \frac{1}{\lambda} \big(r-J_{\lambda}(r)\big) \quad \text{for every } r \in \R.
    \end{equation*}
\end{defn}
The proofs of the following properties of the Yosida regularization can be found, e.g., in \cite[Chapter 2]{BAR_2010} and \cite[Chapter II]{BRE_1973}.
\begin{lemma} \label{lemma:yosida}
    For every $\lambda\in(0,1)$, the following properties hold: (i) $\gl(r) \in \gamma(J_{\lambda}(r))$ for every $r \in \R$; (ii) $\gl$ is single-valued, monotone, and Lipschitz continuous with Lipschitz constant $1/\lambda$; (iii) $\gamma^{\lambda}(0)=0$. Moreover, the function $\Gamma_\lambda(r):=\int_0^r\gamma^\lambda(\rho)\,d\rho$ is convex, of class $C^1$, satisfies $0\le\Gamma_\lambda\le\Gamma$, and
    \begin{equation}
    \label{eq:moreau}
        \Gamma_\lambda(r)=\Gamma(J_\lambda(r))+\frac{1}{2\lambda}|r-J_\lambda(r)|^2\quad\text{for every }r\in\R.
    \end{equation}
\end{lemma}
We set $F_\lambda:=\Gamma_\lambda+\Pi$ and define the regularized energy
\begin{equation}
\label{eq:energy-lambda}
    \mathcal E^\lambda_s(v):=\frac12\mathcal B_{J_s}(v)+\int_\Omega F_\lambda(v(x))\,dx,\quad v\in H^s(\qo),
\end{equation}
so that $\mathcal E^\lambda_s\le\mathcal E_s$ by Lemma~\ref{lemma:yosida}. The growth condition \eqref{grow_cond} is inherited by $F_\lambda$, up to an arbitrarily small loss in the constant.

\begin{lemma}[{\cite[Lemma 2.19, Remark 2.22]{DAV_GAV_LOM_2024}}]
    \label{lem:growth-FlambdaDGL24}
    Assume \eqref{grow_cond}. Then there exist $\lambda_0>0$, $a_1'\in(a_1,\frac{1}{4C_{P,\Lambda}})$, and $a_2'>0$ such that
    \begin{equation}
        F_\lambda(r)\geq -a_1'|r|^2-a_2'\quad\text{for every }r\in\R\text{ and every }\lambda\in(0,\lambda_0].
    \end{equation}
\end{lemma}
In the rest of the paper we will denote by $s_*$ the constant provided by Proposition \ref{prop:nonloc_poinc}, and by $a_1'$, $a_2'$ the constants provided by Lemma \ref{lem:growth-FlambdaDGL24}.

\section{Nonlocal-to-local convergence} \label{sec:main-result}

We begin by introducing a variational formulation of the system \eqref{main_prob}.
\begin{defn} \label{def_s_weak_sol}
    Let $T>0$ and $s\in(0,1)$ be fixed. A weak solution to the problem \eqref{main_prob} associated with the initial datum $u_0 \in H^1(\Omega)$ is a triple $(u_s,w_s,\xi_s)$ such that
    \begin{align*}
        u_s &\in L^{\infty}(0,T;H^s(\qo)) \cap H^1(0,T;[H^1(\Omega)]'), \\
        w_s &\in L^2(0,T;H^1(\Omega)), \\
        \xi_s &\in L^2(0,T;L^2(\Omega)), \quad \xi_s \in \gamma(u_s) \text{ a.e.\ in } \Omega \times (0,T),
    \end{align*}
    with $u_s(0)=u_0$ a.e.\ in $\Omega$, and satisfying
    \begin{equation} \label{weak_eq_1}
     \int_0^T \braket{\partial_t u_s (t),v}_{[H^1(\Omega)]'} \varphi(t)\, dt + \int_0^T \left( \int_{\Omega} \nabla w_s(t) \cdot \nabla v \ dx \right) \varphi(t)\, dt =0,
    \end{equation}
    \begin{equation} \label{weak_eq_2}
    \begin{split}
         \int_0^T  \left(\int_{\Omega} w_s(t)\, v\,dx\right) \varphi(t)\, dt = \int_0^T  \mathcal B_{J_s}(u_s(t),v)\, \varphi(t)\, dt \\
         + \int_0^T \left(\int_{\Omega} \big(\xi_s(t)+ \pi(u_s(t))\big)v\,dx\right) \varphi(t)\,dt,
    \end{split} 
    \end{equation}
    for every $v \in H^1(\R^N)$ and every $\varphi \in L^2(0,T)$.
\end{defn}

\begin{remark}
\label{rem:weak-form}
Both sides of \eqref{weak_eq_2} are continuous in $v$ with respect to the norm $(\|v\|^2_{L^2(\Omega)}+\mathcal B_{J_s}(v))^{1/2}$, and $C^\infty_c(\R^N)$ is dense in $H^s(\qo)$ (see Remark \ref{rem:comp}). Hence, \eqref{weak_eq_2} holds for every $v\in H^s(\qo)$, and in particular for $v=1$. Moreover, choosing in \eqref{weak_eq_1} a function $v\in H^1(\R^N)$ with $v=1$ on $\Omega$, we observe that $m(\partial_t u_s(t)) = 0$ for a.e.\ $t \in (0,T)$, so that
\begin{equation} \label{mean_u_0}
    m(u_s(t)) = m(u_0) \quad \text{for every } t \in [0,T].
\end{equation}
\end{remark}
For the fractional kernel, existence follows from \cite[Theorem 4.5]{DAV_GAV_LOM_2024}, applied with $L=-\Delta$ endowed with homogeneous Neumann boundary conditions, which is admissible after rewriting the problem as a Cahn--Hilliard system driven by a regional operator (see \cite[Section 4.3.3]{DAV_GAV_LOM_2024}). The same strategy applies to the kernels $J_s$: problem \eqref{main_prob} can be rewritten as a system driven by a regional bilinear form, for which the argument of \cite[Theorem 4.5]{DAV_GAV_LOM_2024} can be carried out as well.

\begin{prop}[Existence for fixed $s$]\label{prop:wellposed-s}
Let $s\in[s_*,1)$ and $T>0$. Assume that \ref{K1}--\ref{K2} and the assumptions on the potential and the initial datum of Section \ref{subsec:assumption-potential} hold. Then, problem \eqref{main_prob} admits a weak solution $(u_s,w_s,\xi_s)$ in the sense of Definition~\ref{def_s_weak_sol}, which satisfies
\begin{equation}\label{eq:estimate3dgl}
\frac12\int_0^t\|\nabla w_s(\tau)\|^2_{L^2(\Om)}\,d\tau + \mathcal E_s(u_s(t)) \le \mathcal E_s(\tilde u_0) \quad\text{for every }t\in[0,T],
\end{equation}
where $\tilde{u}_0$ is defined in \eqref{def:u_0_bar}. 
\end{prop}
\begin{proof}
    First, we set
    \begin{equation*}
        K_{J_s}^\Omega(x,y):=J_s(x,y)+\int_{\Omega^c}\frac{J_s(x,z)\,J_s(z,y)}{\int_\Omega J_s(\eta,z)\,d\eta}\,dz,\quad \text{for every }x,y\in\Omega,\ x\neq y.
    \end{equation*}
    Arguing as in \cite[Lemma A.2]{AUD_NAV_ROS_2023} (see also \cite[Lemma 4.14] {DAV_GAV_LOM_2024}), whose proof relies only on the symmetry of the kernel and the nonlocal Neumann condition, the bilinear form $\mathcal{B}_{J_s}$ can be expressed as 
    \begin{equation*}
        \mathcal B_{J_s}(u,v)=\frac12\iint_{\Omega\times\Omega}\big(u(x)-u(y)\big)\big(v(x)-v(y)\big)K_{J_s}^\Omega(x,y)\,dx\,dy,
    \end{equation*}
    for every $u \in H^s(\qo)$ such that $\mathcal{N}_{J_s}u=0$ in $\Om^c$ and $v \in H^s(\qo)$.
    
    By \ref{K1} the kernel $K_{J_s}^\Omega$ is symmetric, and by \ref{K2}
    \begin{equation*}
        \Lambda^{-3}\,C(N,s)\,K^s_\Omega(x,y)\le K_{J_s}^\Omega(x,y)\le\Lambda^3\,C(N,s)\,K^s_\Omega(x,y)\quad \text{for every }x,y\in\Omega,\ x\neq y,
    \end{equation*}
    where
    \begin{equation*}
        K^s_{\Om}(x,y)= \frac{1}{\abs{x-y}^{N+2s}} + \int_{\Om^c} \frac{dz}{\abs{x-z}^{N+2s}\abs{y-z}^{N+2s}\int_{\Om}\frac{d\eta}{\abs{z-\eta}^{N+2s}}}
    \end{equation*}
    is the regional kernel associated with the fractional Laplacian with nonlocal Neumann boundary conditions.
    
     In particular, $K_{J_s}^\Omega \geq J_s \geq \Lambda^{-1}\nu_s$ and, by \cite[Proposition 2.1]{AUD_NAV_ROS_2023}, $K_{J_s}^\Omega$ satisfies the two-sided estimate  
     \begin{equation*}
         \frac{1}{C(N,\Om,s,\Lambda)} K_{J_s}^{\Om}(x,y) \leq \frac{1+\log^- \left( \frac{d_{x,y}}{\abs{x-y}}\right)}{\abs{x-y}^{N+2s}} \leq C(N,\Om,s,\Lambda) K_{J_s}^{\Om}(x,y) \quad \text{for every } x,y \in \Om,
     \end{equation*}
     with $d_{x,y}:=\min\{\mathrm{dist}(x,\partial \Om),\mathrm{dist}(y,\partial \Om)\}$.
     
     Moreover, the identity above with $u=v=\tilde u_0$, Lemma~\ref{lem:neumann-ext} and \eqref{eq:B-H1} show that $u_0$ has finite energy with respect to $K_{J_s}^\Omega$.
    Hence, following the argument of \cite[Section 4.2.3]{DAV_GAV_LOM_2024}, one sees that $K_{J_s}^\Omega$ satisfies the hypotheses on the regional kernels of \cite[Theorem 4.5]{DAV_GAV_LOM_2024} (see also \cite[Section 2.3]{DAV_GAV_LOM_2024}). Therefore, the arguments of \cite[Theorem 4.5]{DAV_GAV_LOM_2024} and \cite[Theorem 4.13]{DAV_GAV_LOM_2024} can be applied with $q=2$, $\phi(r)=r/2$ and the Neumann Laplacian in the first equation. Exploiting these results, we obtain, for every $s\in[s_*,1)$, a weak solution of \eqref{main_prob} in the sense of Definition~\ref{def_s_weak_sol}.
    Moreover, such a solution satisfies the energy estimate \eqref{eq:estimate3dgl} (cf.\ \cite[(4.12)]{DAV_GAV_LOM_2024}).
\end{proof}

Concerning uniqueness, \cite[Theorem 4.5]{DAV_GAV_LOM_2024}  also yields that, under the same hypotheses, $u_s$ is unique. Moreover, the pair $(w_s,\xi_s)$ is unique if $\Gamma$ is differentiable, while it may fail to be unique if $\gamma$ is multivalued at some point of $\mathrm{int}\,D(\gamma)$ (see \cite[Theorem 4.5 and Remark 4.6]{DAV_GAV_LOM_2024}). In the following lemma, we show that the pair $(w_s,\xi_s)$ is actually unique if $\gamma(m(u_0))$ is a singleton and the set of points at which $\gamma$ is multivalued is $\delta$-separated.
\begin{lemma}
\label{lem:uniq-nonlocal}
Under the assumptions of Section \ref{subsec:assumption-potential} and \ref{K1}--\ref{K4}, let $s\in \left[\frac12,1\right)$ and assume that $\gamma(m(u_0))$ is a singleton. Let $D$ be the set of points $r\in\R$ such that $\gamma(r)$ contains more than one element. Assume that $D$ is $\delta$-separated, i.e., there exists $\delta>0$ such that, for all distinct $d_1,d_2\in D$, it holds that $|d_1-d_2|\geq\delta$. Let $(u_1,w_1,\xi_1)$ and $(u_2,w_2,\xi_2)$ be two weak solutions of \eqref{main_prob} in the sense of Definition~\ref{def_s_weak_sol}, with the same initial datum $u_0$. Then $(u_1,w_1,\xi_1)=(u_2,w_2,\xi_2)$.
\end{lemma}
\begin{proof}
By \cite[Theorem 4.5]{DAV_GAV_LOM_2024}, we have $u_1=u_2=:u$. 
Set $W:=w_1-w_2$. 
By \eqref{weak_eq_1}, 
\begin{equation*}
    \int_\Omega\nabla W(t)\cdot\nabla v\,dx=0 \quad \text{for every } v\in H^1(\R^N) \text{ and a.e.\ } t\in(0,T),
\end{equation*}  
so that $c_W:=m(W)\in L^2(0,T)$ and $W(x,t)=c_W(t)$ a.e.\ in $\Omega\times(0,T)$. 
The equality $u_1=u_2$ and \eqref{weak_eq_2} give 
\begin{equation*}
    \int_\Omega(W-\xi_1+\xi_2)v\,dx=0 \quad \text{ for every } v\in H^1(\R^N) \text{ and a.e.\ } t\in(0,T),
\end{equation*}
which implies $\xi_1-\xi_2=W$ a.e.\ in $\Omega\times(0,T)$. 

Since $u\in L^\infty(0,T;H^s(Q_\Om))$, there exists a set $\Theta\subset(0,T)$ with $|(0,T)\setminus \Theta|=0$ such that, for every $t\in \Theta$, $u(t)\in H^s(\qo)$ and
\begin{equation*}
    \xi_1(x,t),\ \xi_2(x,t)\in\gamma(u(x,t)),\quad \xi_1(x,t)-\xi_2(x,t)=c_W(t)\quad\text{for a.e.\ }x\in\Omega.
\end{equation*}
We claim that $c_W(t)=0$ for every $t\in \Theta$. Fix $t\in \Theta$ and assume by contradiction that $c_W(t)\neq0$. Then, for a.e.\ $x\in\Omega$, the set $\gamma(u(x,t))$ contains the two distinct elements $\xi_1(x,t)$ and $\xi_2(x,t)$, i.e., $u(x,t)\in D$ for a.e.\ $x\in\Omega$. Write $D=\{d_i\}_{i\in I \subseteq \mathbb Z}$ with $d_i\leq d_{i+1}$. Note that, for every $i\in I \subseteq \mathbb Z$, either $d_i=d_{i+1}$ or $d_i\leq d_{i+1}-\delta$. Hence, for a.e.\ $x,y\in\Om$ it holds that 
\begin{equation*}
    \delta |u(x,t)-u(y,t)|\leq |u(x,t)-u(y,t)|^2,
\end{equation*}
which implies
\begin{equation*}
    \int_\Omega\int_\Omega\frac{|u(x,t)-u(y,t)|}{|x-y|^{N+1}}\,dx\,dy\le\delta^{-1}\mathrm{diam}(\Omega)^{2s-1}\,\int_\Omega\int_\Omega\frac{|u(x,t)-u(y,t)|^2}{|x-y|^{N+2s}}\,dx\,dy<+\infty,
\end{equation*}
where the last integral is finite as $u(t)\in H^s(\qo)$. Since $\Omega$ is connected, $u(\cdot,t)$ is constant a.e.\ in $\Omega$ (cf.\ \cite[Proposition 1]{BRE_2002}) and, by \eqref{mean_u_0}, $u(t)\equiv m(u_0)$. Hence $m(u_0)\in D$, which contradicts the assumption that $\gamma(m(u_0))$ is a singleton. Therefore $c_W=0$ a.e.\ in $(0,T)$, and $(u_1,w_1,\xi_1)=(u_2,w_2,\xi_2)$.
\end{proof}

We now turn our attention to the anisotropic Cahn--Hilliard system with conormal boundary conditions in \eqref{loc-problem-A}. Again, we start by giving the definition of a weak solution.
\begin{defn} \label{def_local_weak_sol}
    Let $T>0$ be fixed and let $\mathbb A$ be a measurable, symmetric matrix field such that, for some $\alpha\geq1$,
    \begin{equation} \label{loc_ell}
        \alpha^{-1}|\xi|^2\le \mathbb A(x)\xi\cdot\xi\le\alpha|\xi|^2 \quad\text{for a.e.\ }x\in\Omega\text{ and every }\xi\in\mathbb R^N.
    \end{equation}
    A weak solution to the anisotropic Cahn--Hilliard problem \eqref{loc-problem-A} is a triple $(u,w,\xi)$ such that
    \begin{align*}
        u &\in L^{\infty}(0,T;H^1(\Omega)) \cap H^1(0,T;[H^1(\Omega)]'), \\
        w &\in L^2(0,T;H^1(\Omega)), \\
        \xi &\in L^2(0,T;L^2(\Omega)), \quad \xi \in \gamma(u) \text{ a.e.\ in } \Omega \times (0,T),
    \end{align*}
    with $u(0)=u_0$ a.e.\ in $\Omega$, and satisfying
    \begin{equation}
        \label{eq:weak-sol-loc-1}
        \int_0^T \braket{\partial_t u,v}_{[H^1(\Omega)]'} \varphi (t)\, dt + \int_0^T \left( \int_{\Omega}  \nabla w \cdot \nabla v\, dx \right) \varphi (t)\, dt =0,
    \end{equation}
    \begin{equation}
        \label{eq:weak-sol-loc-2}
            \int_0^T \left( \int_{\Omega} w \, v \, dx \right) \varphi (t)\, dt   = \int_0^T \left ( \int_{\Omega} \mathbb A\nabla u \cdot \nabla v\, dx \right) \varphi (t)\, dt + \int_0^T \left (\int_{\Omega} [\xi+ \pi(u)] v\, dx \right)\varphi (t)\, dt,
    \end{equation}
    for every $v \in H^1(\Omega)$ and every $\varphi \in L^2(0,T)$.
\end{defn}

\begin{remark}
    For $\mathbb A=\mathrm{Id}$, the well-posedness of \eqref{loc-problem-A} is classical: see \cite{ELL_ZHE_1986} for regular potentials, \cite{ABE_WIL_2007,DEB_DET_1995,ELL_LUC_1991} for the logarithmic potential, \cite{BLO_ELL_1991} for the double-obstacle potential, \cite{KEN_NIE_PAW_1995} for general maximal monotone graphs, and \cite[Chapters 3--4]{MIR_BOOK} for an overview. For a constant matrix $\mathbb A$, \eqref{loc-problem-A} is a special case of the anisotropic Cahn--Hilliard system of \cite{GAR_KNO_WIT_2023}, with anisotropy $A(p)=\frac12\mathbb Ap\cdot p$ and constant mobility. There, existence and uniqueness of weak solutions are proved for the logarithmic potential and for a class of regular potentials \cite[Proposition 2.2, Theorems 2.5 and 2.7]{GAR_KNO_WIT_2023} (see also \cite{ABE_TER_2025}). For a general matrix field, \eqref{loc-problem-A} fits into the abstract framework of \cite{COL_GIL_SPR_2019}. For $N=3$ and $\partial\Omega$ smooth, \cite[Theorem 2.6]{COL_GIL_SPR_2019} gives the existence of a solution in a weaker sense than Definition~\ref{def_local_weak_sol}, since $\xi$ is not required to belong to $L^2(0,T;L^2(\Omega))$.
\end{remark}

Since \eqref{main_prob} admits a weak solution for every $s\in[s_*,1)$, Theorem~\ref{thm:main_theorem} yields the existence of a weak solution of \eqref{loc-problem-A} (see Remark \ref{rem:local-existence}), in the sense of Definition~\ref{def_local_weak_sol}, for every matrix field $\mathbb A$ given by \eqref{eq:def-A} for some family of kernels satisfying \ref{K1}--\ref{K4}. This existence result can also be obtained directly, for every measurable, symmetric matrix field $\mathbb A$ satisfying \eqref{loc_ell}, by adapting the standard argument for the case $\mathbb A=\mathrm{Id}$ and a general maximal monotone graph $\gamma$, based on the Yosida approximation of $\gamma$ (see \cite{KEN_NIE_PAW_1995} and \cite[Chapters 3--4]{MIR_BOOK}; see also \cite{COL_GIL_SPR_2014} and \cite[Section 4.2]{DAV_SCA_TRU_2021}). We shall only need the following uniqueness property, which relies on standard estimates in $[H^1(\Omega)]'$ (cf.\ \cite[Theorem 2.6]{COL_GIL_SPR_2019}).

\begin{lemma}
\label{lem:uniq-local}
Let $(u_1,w_1,\xi_1)$ and $(u_2,w_2,\xi_2)$ be two weak solutions of \eqref{loc-problem-A} in the sense of Definition~\ref{def_local_weak_sol}, with the same initial datum $u_0$. Then $u_1=u_2$, and there exists $c\in L^2(0,T)$ such that $w_1-w_2=\xi_1-\xi_2=c(t)$ a.e.\ in $\Omega\times(0,T)$. If, in addition, $\gamma(m(u_0))$ is a singleton, then $c=0$, i.e., $(u_1,w_1,\xi_1)=(u_2,w_2,\xi_2)$.
\end{lemma}
\begin{proof}
Set $U:=u_1-u_2$ and $W:=w_1-w_2$. Taking $v=1$ in \eqref{eq:weak-sol-loc-1}, we get $m(U(t))=0$ for every $t\in[0,T]$, so that $\mathcal FU(t)$ is well defined.
Therefore, we test \eqref{eq:weak-sol-loc-1} and \eqref{eq:weak-sol-loc-2} by $\mathcal FU$ and $-U$, respectively, sum the equalities and exploit \eqref{def:inv_Lap} to obtain
\begin{equation*}
    \begin{split}
    \braket{\partial_tU,\mathcal FU}_{[H^1(\Omega)]'}&=-\int_\Omega\nabla W\cdot\nabla\mathcal FU\,dx=-\int_\Omega WU\,dx\\
    &=-\int_\Omega\mathbb A\nabla U\cdot\nabla U\,dx-\int_\Omega(\xi_1-\xi_2)U\,dx-\int_\Omega\big(\pi(u_1)-\pi(u_2)\big)U\,dx
    \end{split}
\end{equation*}
for a.e.\ $t\in(0,T)$.

By the monotonicity of $\gamma$, the Lipschitz continuity of $\pi$ and \eqref{loc_ell}, we obtain
\begin{equation*}
    \frac12\frac{d}{dt}\|U\|_*^2+\alpha^{-1}\|\nabla U\|^2_{L^2(\Omega)}\le C_\pi\|U\|^2_{L^2(\Omega)}.
\end{equation*}
Furthermore, \eqref{last_ineq_inv_Lap} implies 
\begin{equation*}
    \frac12\frac{d}{dt}\|U\|_*^2+\alpha^{-1}\|\nabla U\|^2_{L^2(\Omega)} \leq C_{\pi} \left( \delta \|\nabla U\|^2_{L^2(\Omega)}+c_{\delta}\|U\|^2_* \right).
\end{equation*}
Hence, choosing $\delta$ small enough, Grönwall's inequality (see \cite[Appendix B.2]{EVA_2010}) gives $U=0$.

Then, \eqref{eq:weak-sol-loc-1} yields 
\begin{equation*}
    \int_\Omega\nabla W(t)\cdot\nabla v\,dx=0 \quad \text{for every } v\in H^1(\Omega) \text{ and } \text{a.e.\ } t\in(0,T),
\end{equation*}
so that $W(t)$ is constant in space for a.e.\ $t$. Setting $c(t):=m(W(t))$, we have $c\in L^2(0,T)$ and $W=c$ a.e.\ in $\Omega\times(0,T)$. Finally, since $u_1=u_2$, \eqref{eq:weak-sol-loc-2} gives $\int_\Omega(W-\xi_1+\xi_2)v\,dx=0$ for every $v\in H^1(\Omega)$ and a.e.\ $t \in (0,T)$, so that $\xi_1-\xi_2=W$ a.e.\ in $\Omega\times(0,T)$.

Assume now that $\gamma(m(u_0))$ is a singleton, and set $u:=u_1=u_2$. Let $D$ be the set of points $r\in\R$ such that $\gamma(r)$ contains more than one element. For $r\in D$, $\gamma(r)$ is an interval with nonempty interior and, by the monotonicity of $\gamma$, $\sup\gamma(r_1)\le\inf\gamma(r_2)$ whenever $r_1<r_2$. Hence the interiors of the intervals $\gamma(r)$, $r\in D$, are pairwise disjoint, and $D$ is countable. Since $u\in L^\infty(0,T;H^1(\Omega))$, there exists a set $\Theta\subset(0,T)$ with $|(0,T)\setminus \Theta|=0$ such that, for every $t\in \Theta$, $u(t)\in H^1(\Omega)$ and
\begin{equation*}
    \xi_1(x,t),\ \xi_2(x,t)\in\gamma(u(x,t)),\quad \xi_1(x,t)-\xi_2(x,t)=c(t)\quad\text{for a.e.\ }x\in\Omega.
\end{equation*}
We claim that $c(t)=0$ for every $t\in \Theta$. Fix $t\in \Theta$ and assume by contradiction that $c(t)\neq0$. Then, for a.e.\ $x\in\Omega$, the set $\gamma(u(x,t))$ contains the two distinct elements $\xi_1(x,t)$ and $\xi_2(x,t)$, i.e., $u(x,t)\in D$. Hence, up to a null set, $\Omega$ is the countable union of the level sets $\{u(t)=r\}$, $r\in D$. Since $\nabla u(t)=0$ a.e.\ on each level set of $u(t)$ \cite[Lemma 7.7]{GIL_TRU_01}, we get $\nabla u(t)=0$ a.e.\ in $\Omega$, and, since $\Omega$ is connected, $u(t)$ is constant. Hence,  $u(t)\equiv m(u_0)$ and $m(u_0)\in D$, which contradicts the assumption that $\gamma(m(u_0))$ is a singleton. Therefore $c=0$ a.e.\ in $(0,T)$, and $(u_1,w_1,\xi_1)=(u_2,w_2,\xi_2)$.
\end{proof}

We can now state our main result, which establishes the convergence, as $s\to1^-$, of the weak solutions of the nonlocal problem \eqref{main_prob} to the weak solution of the local problem \eqref{loc-problem-A}.
\begin{thm}
    \label{thm:main_theorem}
    Suppose that $\Omega$, $F$ and $u_0$ satisfy the assumptions of Section~\ref{sec:preliminaries}. Let the family of kernels $(J_s)_{s\in(0,1)}$ satisfy \ref{K1}--\ref{K4}, and let $\mathbb A$ be the matrix field defined in \eqref{eq:def-A}. Furthermore, assume that $\gamma(m(u_0))$ is a singleton and that the set of points at which $\gamma$ is multivalued is $\delta$-separated. Then, for every $s \in[s_*,1)$, problem \eqref{main_prob} admits a unique weak solution $(u_s,w_s,\xi_s)$ in the sense of Definition~\ref{def_s_weak_sol}, the local problem \eqref{loc-problem-A} admits a unique weak solution $(u,w,\xi)$ in the sense of Definition~\ref{def_local_weak_sol}, and, as $s \to 1^-$,
    \begin{align*}
        w_s &\rightharpoonup w \quad \text{weakly in }L^2(0,T;H^1(\Omega)), \\
        u_s &\to u \quad \text{strongly in } C([0,T];[H^1(\Omega)]'),\\
        u_s(t) &\to u(t) \quad \text{strongly in } L^2(\Omega) \text{ for every } t \in [0,T], \\
        \partial_t u_s &\rightharpoonup \partial_t u \quad \text{weakly in } L^2(0,T;[H^1(\Omega)]'), \\
        \xi_s &\rightharpoonup \xi \quad \text{weakly in } L^2(0,T;L^2(\Omega)).
    \end{align*}
\end{thm}

\begin{remark}
\label{rem:main-thm}
The assumptions on $\gamma$ are satisfied by all the potentials mentioned in Section~\ref{sec:intro}: $\gamma$ is single-valued on its domain for $F_{\mathrm{reg}}$ and $F_{\log}$, it is multivalued only at $\pm1$ for the double-obstacle potential, and $\gamma(m(u_0))$ is a singleton since $m(u_0)\in\mathrm{int}\,D(\gamma)$. For the fractional kernel, $\mathbb A=\mathrm{Id}$ (Example~\ref{ex:kernels}(i)), and Theorem~\ref{thm:main_theorem} shows that the weak solutions of the fractional Cahn--Hilliard system with homogeneous nonlocal Neumann conditions converge to the weak solution of the classical Cahn--Hilliard system with homogeneous Neumann conditions. For the kernels of Example~\ref{ex:kernels} (ii) the limit operator is $-\mathrm{div}(a(x,x)\nabla\,\cdot\,)$, while for those of Example~\ref{ex:kernels} (iii) it is the constant-coefficient anisotropic operator $-|\det M|^{-1}\mathrm{div}((M^TM)^{-1}\nabla\,\cdot\,)$.
\end{remark}
\begin{proof}
    \textbf{Step 0: Energy estimate.}
    For $s\in[s_*,1)$, let $(u_s,w_s,\xi_s)$ be the weak solution of \eqref{main_prob}. As mentioned above, it satisfies the energy estimate \eqref{eq:estimate3dgl}:
    \begin{equation*}
        \frac{1}{2} \int_0^t \Vert \nabla w_s(\tau) \Vert^2_{L^2(\Omega)}\, d\tau + \mathcal{E}_s(u_s(t)) \leq \mathcal E_s(\tilde u_0) \quad \text{for every } t \in [0,T],
    \end{equation*}
    where $\tilde{u}_0$ is defined in \eqref{def:u_0_bar}.

    In the following, the symbol $C$ denotes a positive constant independent of $s \in[s_*,1)$, whose value may change from line to line.

    \textbf{Step 1: Estimates on $u_s$ and $\partial_tu_s$.}
    We first bound the right-hand side of \eqref{eq:estimate3dgl} uniformly in $s$. 
    For every $v\in H^1(\R^N)$, by \eqref{eq:K2-forms}, the inclusion $\qo\subset\R^{2N}$, and \cite[Proposition 3.4]{DIN_PAL_VAL_2012} combined with Plancherel's theorem and the inequality $|\zeta|^{2s}\le1+|\zeta|^2$, we have
    \begin{equation} \label{eq:B-H1}
        \mathcal B_{J_s}(v)\le\Lambda\,\frac{C(N,s)}{2}[v]^2_{H^s(\R^N)} = \Lambda\int_{\R^N}|\zeta|^{2s}|\widehat v(\zeta)|^2\,d\zeta \le\Lambda\,\|v\|^2_{H^1(\R^N)}.
    \end{equation}
    Since $\partial\Omega$ is of class $C^1$, $u_0$ admits an extension $E (u_0)\in H^1(\R^N)$ with $\|E (u_0)\|_{H^1(\R^N)}\le C_E\|u_0\|_{H^1(\Omega)}$ (see, e.g., \cite[Section 5.4]{EVA_2010}). 
    The function $\tilde u_0:=P_{J_s}u_0$ is, among all the extensions of $u_0$ to $\R^N$, the one with the smallest nonlocal energy: by Lemma~\ref{lem:neumann-ext}, $\mathcal B_{J_s}(\tilde u_0)\le\mathcal B_{J_s}(v)$ for every measurable $v$ with $v=u_0$ in $\Omega$. 
    In particular, any extension of $u_0$ provides an upper bound for the energy of $\tilde u_0$, and choosing $v=E (u_0)$, by \eqref{eq:B-H1} we obtain
    \begin{equation*}
        \mathcal B_{J_s}(\tilde u_0)\le\mathcal B_{J_s}(E(u_0)) \le \Lambda\,C_E^2\,\|u_0\|^2_{H^1(\Omega)}.
    \end{equation*}
    Furthermore, since $|\Pi(r)|\le\frac{C_\pi}{2}r^2$, we also have 
    \begin{equation*}
        \int_\Omega F(u_0)\,dx\le\|\Gamma(u_0)\|_{L^1(\Omega)}+C\|u_0\|^2_{L^2(\Omega)}.
    \end{equation*}
    Hence, $\mathcal E_s(\tilde u_0)\le C$ for every $s\in[s_*,1)$, and, since the first term in \eqref{eq:estimate3dgl} is nonnegative,
    \begin{equation} \label{eq:energy-sup}
        \sup_{t \in [0,T]} \mathcal{E}_s(u_s(t)) \leq C.
    \end{equation}
    We now bound $u_s$. By the growth condition \eqref{grow_cond}, for every $t\in[0,T]$,
    \begin{equation*}
    \begin{split}
        \mathcal{E}_s(u_s(t)) &\geq \frac{1}{2}\mathcal B_{J_s}(u_s(t)) - a_1 \Vert u_s(t)\Vert^2_{L^2(\Omega)} -  a_2 \abs{\Omega} \\
        &\geq \frac{1}{2}\mathcal B_{J_s}(u_s(t)) - 2 a_1 \Vert u_s(t) - m(u_s(t)) \Vert^2_{L^2(\Omega)} - 2 a_1 \Vert m(u_s(t))\Vert^2_{L^2(\Omega)} -  a_2 \abs{\Omega}.
    \end{split}
    \end{equation*}
    By the nonlocal Poincaré inequality \eqref{eq:poinc-general},
     \begin{equation*}
        \Vert u_s(t) - m(u_s(t)) \Vert^2_{L^2(\Omega)} \leq C_{P,\Lambda}\, \mathcal B_{J_s}(u_s(t)),
    \end{equation*}
    where $C_{P,\Lambda}$ depends only on $N$, $\Omega$ and $\Lambda$. Hence, by \eqref{mean_u_0},
    \begin{equation} \label{eq:coercivity_hom}
            \mathcal{E}_s(u_s(t)) \geq \left( \frac{1}{2} -2a_1 C_{P,\Lambda}\right) \mathcal B_{J_s}(u_s(t)) - (2a_1 \abs{m(u_0)}^2 + a_2) \abs{\Omega},
    \end{equation}
    where the coefficient of $\mathcal B_{J_s}(u_s(t))$ is positive, since $a_1 < \frac{1}{4C_{P,\Lambda}}$. Therefore, by \eqref{eq:energy-sup},
    \begin{equation} \label{bound_L^2_u_s}
            \mathcal B_{J_s}(u_s(t)) \leq C \mathcal{E}_s(u_s(t)) + C(2a_1 \abs{m(u_0)}^2 + a_2) \abs{\Omega} \leq C \quad\text{for every }t\in[0,T],
    \end{equation}
    and, by \eqref{eq:poinc-general} again,
    \begin{equation} 
    \begin{split}
        \sup_{t\in[0,T]} \Vert u_s(t)\Vert_{L^2(\Omega)}^2 &\leq 2\sup_{t\in[0,T]} \Vert u_s(t) - m(u_0)\Vert_{L^2(\Omega)}^2 + 2\abs{\Omega} \abs{m(u_0)}^2 \\ &\leq 2C_{P,\Lambda} \sup_{t\in[0,T]} \mathcal B_{J_s}(u_s(t)) + C  \leq C.
    \end{split}\label{eq:C(L^2)_est_uls}
    \end{equation}
    Moreover, \eqref{eq:coercivity_hom} gives $\mathcal E_s(u_s(t))\ge-C$ for every $t\in[0,T]$. Therefore, \eqref{eq:estimate3dgl} with $t=T$ and the Poincaré--Wirtinger inequality $\Vert w_s - m(w_s)\Vert_{H^1(\Omega)}\le C\Vert\nabla w_s\Vert_{L^2(\Omega)}$ yield
    \begin{equation} \label{est:bbm}
        \int_0^T \Vert w_s(t) - m(w_s(t))\Vert^2_{H^1(\Omega)}\, d t \leq C.
    \end{equation}
    Since $-\Delta \colon H^1(\Omega) \to [H^1(\Omega)]'$ is bounded and vanishes on constants, \eqref{est:bbm} gives
    \begin{equation*}
        \Vert \Delta w_s \Vert^2_{L^2(0,T;[H^1(\Omega)]')} \leq C,
    \end{equation*}
    and, by comparison in the first equation of \eqref{main_prob}, 
    \begin{equation*}
        \Vert \partial_t u_s \Vert^2_{L^2(0,T;[H^1(\Omega)]')} \leq C.
    \end{equation*}

    \textbf{Step 2: Estimates on $\xi_s$ in $L^2(0,T;L^1(\Omega))$ and on $w_s$.}
    The estimates on $\xi_s$ cannot be obtained directly by testing \eqref{weak_eq_2} with $\xi_s$, as it may not belong to $H^s(\qo)$. We obtain them from the approximating problems \eqref{approx_eq_1}--\eqref{approx_eq_2} of Appendix~\ref{app:approx}, by means of which $(u_s,w_s,\xi_s)$ is constructed in \cite{DAV_GAV_LOM_2024}. 
    
    For $\lambda\in(0,\lambda_0]$, let $(\uls,\wls)$ be the solution of \eqref{approx_weak_eq_1}--\eqref{approx_weak_eq_2}. By \cite[Theorem 4.5]{DAV_GAV_LOM_2024}, it holds that $\uls\to u_s$ strongly in $C([0,T];L^2(\Omega))$ as $\lambda\to0$. By Lemmas~\ref{lem:app-L1} and~\ref{lem:app-L2}, from every sequence $\lambda_k \to 0$ we can extract a subsequence (not relabeled) such that, for some functions $\tilde w\in L^2(0,T;H^1(\Omega))$ and $\zeta\in L^2(0,T;L^2(\Omega))$,
    \begin{equation*}
        w^{\lambda_k}_s\rightharpoonup\tilde w\ \text{ weakly in }L^2(0,T;H^1(\Omega)),\quad \gamma^{\lambda_k}(u^{\lambda_k}_s)\rightharpoonup\zeta\ \text{ weakly in } L^2(0,T;L^2(\Omega)).
    \end{equation*}
    Recalling that $\gamma^\lambda(r)\in\gamma(J_\lambda(r))$, where $J_\lambda$ is the resolvent of $\gamma$, and that $|J_\lambda(r)-r| = \lambda |\gamma^\lambda(r)|$, we notice that
    \begin{equation*}
        \|J_{\lambda}(\uls)-\uls\|_{L^2(0,T;L^2(\Omega))}\le\lambda\|\gamma^{\lambda}(\uls)\|_{L^2(0,T;L^2(\Omega))}\to0 \quad \text{ as } \lambda \to 0^+.
    \end{equation*}
    Since $\gamma$ induces a maximal monotone operator in $L^2(0,T;L^2(\Omega))$, whose graph is closed with respect to strong-weak convergence (see \cite[Proposition~2.5]{BRE_1973}), we conclude that $\zeta\in\gamma(u_s)$ a.e.
    
    Therefore, passing to the limit in \eqref{approx_weak_eq_1}--\eqref{approx_weak_eq_2}, we obtain that $(u_s,\tilde w,\zeta)$ is a weak solution of \eqref{main_prob}. By Lemma~\ref{lem:uniq-nonlocal}, $\tilde w=w_s$ and $\zeta=\xi_s$. Since this limit depends neither on the sequence $\{\lambda_k\}_k$ nor on the subsequence, the whole family converges as $\lambda\to0$:
    \begin{equation} \label{eq:conv_approx_prob}
        \wls \rightharpoonup w_s \text{ weakly in } L^2(0,T;H^1(\Om)), \quad \gamma^{\lambda}(\uls) \rightharpoonup \xi_s  \text{ weakly in } L^2(0,T;L^2(\Om)).
    \end{equation}
    The map $v\mapsto\Vert v\Vert_{L^2(0,T;L^1(\Omega))}$ is convex and continuous on $L^2(0,T;L^2(\Omega))$. Hence, it is weakly lower semicontinuous on $L^2(0,T;L^2(\Omega))$ (see, e.g., \cite[Corollary 3.9]{BRE_2011}). Then, \eqref{eq:conv_approx_prob} and Lemma~\ref{lem:app-L1} give
    \begin{equation} \label{est_xi_L1}
        \Vert \xi_s\Vert_{L^2(0,T;L^1(\Omega))} \leq \liminf_{\lambda\to0}\Vert \gamma^\lambda(\uls)\Vert_{L^2(0,T;L^1(\Omega))}\le C.
    \end{equation}
    We now estimate $w_s$. Estimate \eqref{est:bbm} only controls $w_s - m(w_s)$, so that we have to bound $m(w_s)$ in $L^2(0,T)$. We take $v=1$ in \eqref{weak_eq_2}, which is admissible as noted in Remark~\ref{rem:weak-form}. As $\mathcal B_{J_s}(u_s,1)=0$, we get
    \begin{equation*}
        m(w_s(t))=m\big(\xi_s(t)\big)+m\big(\pi(u_s(t))\big)\quad\text{for a.e.\ }t\in(0,T).
    \end{equation*}
    Since $\pi$ is Lipschitz continuous and $\pi(0)=0$, we have 
    \begin{equation*}
        |m(\pi(u_s(t)))|\le C_\pi|\Omega|^{-1/2}\|u_s(t)\|_{L^2(\Omega)},
    \end{equation*}
    so that, by \eqref{eq:C(L^2)_est_uls},
    \begin{equation*}
        \int_0^T\abs{m(\pi(u_s(t)))}^2 dt \leq C.
    \end{equation*}
    By Jensen's inequality and \eqref{est_xi_L1},
    \begin{equation*}
    \Vert m(\xi_s) \Vert^2_{L^2(0,T)} = \int_0^T \abs{m(\xi_s(t))}^2 dt \leq C \Vert \xi_s \Vert^2_{L^2(0,T;L^1(\Omega))}\le C.
    \end{equation*}
    Therefore, $m(w_s)$ is bounded in $L^2(0,T)$, and, by \eqref{est:bbm},
    \begin{equation} \label{est_wls}
        \Vert w_s \Vert^2_{L^2(0,T;H^1(\Omega))} \leq C.
    \end{equation}

    \textbf{Step 3: Estimate on $\xi_s$ in $L^2(0,T;L^2(\Omega))$.}
    By \eqref{eq:conv_approx_prob}, Lemma~\ref{lem:app-L2} and the weak lower semicontinuity of the norm,
   \begin{equation} \label{est_xi}
        \Vert \xi_s \Vert_{L^2(0,T;L^2(\Omega))} \leq \liminf_{\lambda\to0}\Vert \gamma^\lambda(\uls)\Vert_{L^2(0,T;L^2(\Omega))}\le C.
    \end{equation}

    \textbf{Step 4: Compactness.}
    
    By the bounds of Steps 1--3, from every sequence $s_n\to1^-$ we can extract a subsequence (not relabeled) such that, for some functions $u \in L^{\infty}(0,T;L^2(\Omega)) \cap H^1(0,T;[H^1(\Omega)]')$, $w\in L^2(0,T;H^1(\Omega))$ and $\xi\in L^2(0,T;L^2(\Omega))$, we have
    \begin{equation*}
        \begin{split}
            u_{s_n} &\overset{*}{\rightharpoonup} u \quad \text{weakly* in } L^{\infty}(0,T;L^2(\Omega)), \\
            \partial_t u_{s_n} &\rightharpoonup \partial_t u \quad \text{weakly in } L^2(0,T;[H^1(\Omega)]'),\\
            w_{s_n} &\rightharpoonup w \quad \text{weakly in } L^2(0,T;H^1(\Omega)), \\
            \xi_{s_n} &\rightharpoonup \xi \quad \text{weakly in } L^2(0,T;L^2(\Omega)),
        \end{split}
    \end{equation*}
    as $n \to +\infty$.
    Moreover, the compact embedding of $L^2(\Omega)$ into $[H^1(\Omega)]'$ and the Aubin--Lions--Simon lemma \cite[Section 8, Corollary 4]{SIM_1987} give, up to a further subsequence,
    \begin{equation} \label{strong_conv_us}
        u_{s_n} \to u \quad \text{strongly in } C([0,T];[H^1(\Omega)]').
    \end{equation}
    We improve this convergence by means of Proposition~\ref{prop:key_tool}. Fix $t\in[0,T]$. By \eqref{bound_L^2_u_s} and \eqref{eq:C(L^2)_est_uls}, the family $\{u_{s_n}(t)\}_n$ satisfies the assumptions of Proposition~\ref{prop:key_tool}, so every subsequence of $\{u_{s_n}(t)\}_n$ has a further subsequence converging strongly in $L^2(\Omega)$ to some $v^t \in H^1(\Omega)$. By \eqref{strong_conv_us}, $v^t = u(t)$. Hence, the whole sequence converges, namely
    \begin{equation*}
        u_{s_n}(t) \to u(t) \quad \text{strongly in } L^2(\Omega)\quad\text{for every } t \in [0,T].
    \end{equation*}
    Exploiting \eqref{eq:C(L^2)_est_uls} and the dominated convergence theorem applied to $t\mapsto\Vert u_{s_n}(t)-u(t) \Vert^2_{L^2(\Omega)}$, we obtain
    \begin{equation*}
        u_{s_n} \to u \quad \text{strongly in } L^2(0,T;L^2(\Omega)),
    \end{equation*}
    and, since $\pi$ is Lipschitz continuous,
    \begin{equation*}
        \pi(u_{s_n}) \to \pi(u) \quad \text{strongly in } L^2(0,T;L^2(\Omega)).
    \end{equation*}
    We now show that $u\in L^\infty(0,T;H^1(\Omega))$. Fix $t\in[0,T]$ and $v\in H^1(\R^N)$. By Proposition~\ref{prop:key_tool}, applied to the family $\{u_{s_n}(t)\}_n$ and to the constant family $v$, which is admissible by \eqref{eq:B-H1}, along a subsequence we have 
    \begin{equation*}
        \lim_{n \to \infty}\mathcal B_{J_{s_n}}(u_{s_n}(t),v) = \int_\Omega\mathbb A\nabla u(t)\cdot\nabla v\,dx, \quad \lim_{n \to \infty} \mathcal B_{J_{s_n}}(v) = \int_\Omega\mathbb A\nabla v\cdot\nabla v\,dx.
    \end{equation*}
    Hence, by the Cauchy--Schwarz inequality for $\mathcal B_{J_s}$ and \eqref{bound_L^2_u_s},
    \begin{equation*}
        \int_\Omega\mathbb A\nabla u(t)\cdot\nabla v\,dx\le C\Big(\int_\Omega\mathbb A\nabla v\cdot\nabla v\,dx\Big)^{1/2}.
    \end{equation*}
    Choosing as $v$ an extension of $u(t)$ in $H^1(\R^N)$ and using (b) in Remark \ref{rem:A-properties}, we obtain $\|\nabla u(t)\|^2_{L^2(\Omega)}\le\Lambda C^2$ for every $t\in[0,T]$, so that $u\in L^\infty(0,T;H^1(\Omega))$.

    \textbf{Step 5: Identification of the limit.}
    Fix $v\in H^1(\R^N)$ and $t\in(0,T)$. By Proposition~\ref{prop:key_tool} and Step 4, every subsequence of $\{\mathcal B_{J_{s_n}}(u_{s_n}(t),v)\}_n$ has a further subsequence converging to $\int_\Omega\mathbb A\nabla u(t)\cdot\nabla v\,dx$. Because this limit does not depend on the subsequence,
    \begin{equation*}
            \lim_{n\to\infty} \mathcal B_{J_{s_n}}(u_{s_n}(t),v) = \int_{\Omega} \mathbb A\nabla u(t) \cdot \nabla v\, dx
    \end{equation*}
    for every $v \in H^1(\R^N)$ and every $t\in (0,T)$.
    Moreover, by the Cauchy--Schwarz inequality, \eqref{bound_L^2_u_s} and \eqref{eq:B-H1},
    \begin{equation*}
        \abs{\mathcal B_{J_s}(u_s(t),v)} \leq \mathcal B_{J_s}(u_s(t))^{1/2}\, \mathcal B_{J_s}(v)^{1/2} \leq C \Vert v\Vert_{H^1(\R^N)}\quad \text{for every } t\in(0,T).
    \end{equation*}
    Hence, the dominated convergence theorem gives
    \begin{equation*}
            \lim_{n\to\infty}\int_0^T  \mathcal B_{J_{s_n}}(u_{s_n}(t),v)\, \varphi(t)\, dt =  \int_0^T \left( \int_{\Omega} \mathbb A\nabla u(t) \cdot \nabla v\, dx \right) \varphi(t)\, dt
    \end{equation*}
    for every $v \in H^1(\R^N)$ and $\varphi \in L^2(0,T)$.

    Thanks to this convergence and those of Step 4, we can let $n\to\infty$ in \eqref{weak_eq_1} and \eqref{weak_eq_2}, and obtain
    \begin{equation*}
        \int_0^T \braket{\partial_t u (t),v}_{[H^1(\Omega)]'} \varphi(t)\, dt + \int_0^T \left( \int_{\Omega} \nabla w(t) \cdot \nabla v \ dx \right) \varphi(t)\, dt =0,
    \end{equation*}
    \begin{equation*}
    \begin{split}
    \int_0^T  \left(\int_{\Omega} w(t)\, v \ dx \right) \varphi(t)\, dt &= \int_0^T \left( \int_{\Omega} \mathbb A\nabla u(t) \cdot \nabla v\, dx \right) \varphi(t)\, dt   \\
    &\quad + \int_0^T  \left(\int_{\Omega} \xi(t)\, v \ dx \right) \varphi(t)\, dt + \int_0^T \left(\int_{\Omega} \pi(u(t))\, v \ dx \right) \varphi(t)\, dt
    \end{split}
    \end{equation*}
    for every $v \in H^1(\R^N)$ and $\varphi \in L^2(0,T)$. Since every $v\in H^1(\Omega)$ admits an extension in $H^1(\R^N)$, these identities are exactly \eqref{eq:weak-sol-loc-1} and \eqref{eq:weak-sol-loc-2}. Moreover, $u(0)=u_0$ a.e.\ in $\Omega$, since $u_{s_n}(0)=u_0$ for every $n$, and \eqref{strong_conv_us} holds.

    It remains to prove that $\xi\in\gamma(u)$ a.e.\ in $\Omega\times(0,T)$. Let $\zeta, \eta  \in L^2(0,T;L^2(\Omega))$ be such that $\zeta \in \gamma(\eta)$ a.e.\ in $\Omega\times(0,T)$. Since $\xi_{s_n}\in\gamma(u_{s_n})$ a.e.\ in $\Omega\times(0,T)$, the monotonicity of $\gamma$ gives
    \begin{equation*}
        \int_0^T \int_{\Omega} (\xi_{s_n}-\zeta)(u_{s_n}-\eta)\,dx\, dt \geq 0
    \end{equation*}
    for every $n$. 
    As $\xi_{s_n}\rightharpoonup\xi$ weakly and $u_{s_n}\to u$ strongly in $L^2(0,T;L^2(\Omega))$, we can pass to the limit and obtain
    \begin{equation*}
        \int_0^T \int_{\Omega} (\xi - \zeta) (u-\eta)\,dx\, dt \geq 0
    \end{equation*}
    for every such pair $(\eta,\zeta)$. 
    Thanks to the maximal monotonicity of the operator induced by $\gamma$ on $L^2(0,T;L^2(\Omega))$, we conclude that $\xi \in \gamma(u)$ a.e.\ in $\Omega \times (0,T)$ (see, e.g., \cite[Chapter II]{BRE_1973}, \cite{BAR_2010}). Thus, $(u,w,\xi)$ is a weak solution of \eqref{loc-problem-A} in the sense of Definition~\ref{def_local_weak_sol}.

    Finally, since $\gamma(m(u_0))$ is a singleton, by Lemma~\ref{lem:uniq-local} the limit $(u,w,\xi)$ is the unique weak solution of \eqref{loc-problem-A}; in particular, it depends neither on the sequence $(s_n)_n$ nor on the extracted subsequence. Therefore, every sequence $s_n\to1^-$ has a subsequence along which the convergences in the statement hold, with the same limit $(u,w,\xi)$, and hence they hold for the whole family as $s\to1^-$.
\end{proof}
\begin{remark}[More general potentials]
\label{rem:arbitrary-solutions}
Without the assumptions on $\gamma$ of Theorem~\ref{thm:main_theorem}, the component $u_s$ of a weak solution of \eqref{main_prob} is still unique, but the pair $(w_s,\xi_s)$ may fail to be unique. In this case, the proof of Theorem~\ref{thm:main_theorem} shows that the weak solutions of \eqref{main_prob} obtained as limits of the approximating problems (see \eqref{eq:conv_approx_prob}) converge, up to subsequences and in the topologies of Theorem~\ref{thm:main_theorem}, to a weak solution $(u,w,\xi)$ of \eqref{loc-problem-A}. By Lemma~\ref{lem:uniq-local}, the convergences of $u_s$ and $\partial_tu_s$ hold for the whole family $s\to1^-$, and those of $w_s$ and $\xi_s$ as well if $\gamma(m(u_0))$ is a singleton.
\end{remark}

\begin{remark}[Existence for the local problem]
\label{rem:local-existence}
Since \eqref{main_prob} admits a weak solution for every $s\in[s_*,1)$ (see Proposition \ref{prop:wellposed-s}), the proof of Theorem~\ref{thm:main_theorem}, which does not need the assumptions on $\gamma$ for this purpose (see Remark~\ref{rem:arbitrary-solutions}), also yields the existence of a weak solution of \eqref{loc-problem-A}, in the sense of Definition~\ref{def_local_weak_sol}, for every matrix field $\mathbb A$ given by \eqref{eq:def-A} for some family of kernels satisfying \ref{K1}--\ref{K4}, such as (i)--(iii) of Example~\ref{ex:kernels}, and for $F$ and $u_0$ as in Section~\ref{subsec:assumption-potential}. The proof uses no regularity of $\mathbb A$ beyond uniform continuity and the properties in Remark \ref{rem:A-properties}, and the graph $\gamma$ may be multivalued.
\end{remark}

\section{Rate of convergence}
\label{sec:rate}

In this section we restrict our attention to the case of the fractional Laplacian and we show that the convergence of Theorem~\ref{thm:main_theorem} holds with rate $1-s$. The analysis follows the ideas in \cite{ABE_HUR_2024} and \cite{BUN_DTE_2026}. A natural approach is to compare the solution of the nonlocal problem $u_s$ with a Sobolev extension $\bar u$ of the local solution $u$ to $\R^N$ (recall that if $u$ satisfies a homogeneous Neumann condition on $\partial\Om$ then so does its Sobolev extension). This choice is justified by the error estimate on $(-\Delta)^s-(-\Delta)$ (see Lemma \ref{lem:interior}). However, such an extension $\bar u$ does not satisfy the nonlocal Neumann condition, so that a boundary term involving $\mathcal N_s\bar u$ in $\Om^c$ appears, and estimating this term directly only leads to the rate $\sqrt{1-s}$ (see Remark~\ref{rem:sharp-ubar}). To avoid this, we compare $u_s$  with the extension $P_su$ of $u$ which satisfies the nonlocal Neumann condition: the difference between the two extensions produces a term of order $1-s$, and this yields the global rate $1-s$.

\subsection{Setting and preliminary facts}

\label{subsec:rate-setting}
Throughout this section $N\in\{2,3\}$ and $\Omega\subset\R^N$ is a bounded domain with boundary of class $C^{2,1}$. For every $z\in\partial\Omega$, we denote by $n(z)$ the outward unit normal vector at $z$. Moreover, we assume that the weak solution $(u,w,\xi)$ of the local problem \eqref{loc-problem-A} with $\mathbb A=\operatorname{Id}$, in the sense of Definition~\ref{def_local_weak_sol}, satisfies
\begin{equation}
    u\in L^2(0,T;H^3(\Omega)).
\label{eq:u-H3}
\end{equation}
\begin{remark}\label{rem:strong}
If a weak solution $(u,w,\xi)$ of the local problem satisfies \eqref{eq:u-H3}, then the second equation and the boundary condition hold in the strong sense: namely, for almost every $t\in(0,T)$,
\begin{equation*}
w(t)=-\Delta u(t)+\xi(t)+\pi(u(t))\quad\text{a.e.\ in }\Omega,
\quad\partial_nu(t)=0\quad\text{on }\partial\Omega.
\end{equation*}
\end{remark}

The rate of convergence will be obtained by comparing the solution $u_s$ of the nonlocal problem with $u$. Since $u_s$ is defined on the whole of $\R^N$, while $u$ is defined only in $\Omega$, an extension of $u$ to the whole of $\R^N$ is required. We will use two extensions: a Sobolev extension $\bar u$ of $u$ to $\R^N$, and the Neumann extension $P_su$ of $u$, defined in~\eqref{eq:neumann-ext}. The two extensions play different roles. The function $P_su$ is the natural comparison function, since it satisfies the nonlocal Neumann condition in $\Omega^c$, whereas $\bar u$ is needed to apply the interior estimate of Lemma~\ref{lem:interior} and to carry out the Taylor expansions in the proof of Proposition~\ref{prop:Ns-L2}.

\subsubsection{The Sobolev extension operator}
Let $R>0$ be such that $\overline\Omega\subset B_{R/4}$. 
Since $\partial\Omega$ is of class $C^{2,1}$, standard Sobolev extension theory (cf.\ \cite[Theorem~7.25]{GIL_TRU_01}) provides a bounded linear operator $E:H^3(\Omega)\to H^3_0(B_{R/2})$ such that 
\begin{equation*}
    E\varphi=\varphi \text{ a.e.\ on } \Om, \quad \operatorname{supp} E\varphi\subset\overline{B_{R/2}} \quad \text{for every $\varphi \in H^3(\Om)$.}
\end{equation*}
For convenience, we define for a.e.\ $t \in(0,T)$
\begin{equation} \label{eq:sob-ext}
    \overline{u}(t):= \begin{cases}
        E(u(t)) & \text{in } \overline{B_{R/2}} \\
        0 & \text{in } \R^N \setminus \overline{B_{R/2}}.
    \end{cases}
\end{equation}
In this way, we can think of it as an element of $H^3(\R^N)$ with $\operatorname{supp} \overline{u} (t) \subset\overline{B_{R/2}}$ and
\begin{equation} \label{est:sob_ext}
    \|\overline{u}(t)\|_{H^3(\R^N)}\le C_E\|u(t)\|_{H^3(\Omega)}, \quad \text{ for a.e.\ } t \in (0,T),
\end{equation}
 where $C_E>0$ is a constant depending only on $N, \ R$ and $\Omega$. 
 Note that the extension preserves the local Neumann boundary condition: if $u \in H^3(\Om)$ and $\partial_n u=0$ on $\partial\Omega$, then
\begin{equation}
\nabla \overline{u}(z)\cdot n(z)=0\quad\text{for $\mathcal{H}^{N-1}$-a.e.\  }z\in\partial\Omega.
\label{eq:E-neumann}
\end{equation}

\subsubsection{The nonlocal Neumann extension}
\label{subsec:rate-neumann-ext}
We shall also use the extension of $u$ that satisfies the nonlocal Neumann condition, namely the Neumann extension defined in \eqref{eq:neumann-ext} taken with the fractional kernel, which we denote by $P_s:=P_{\nu_s}$. Explicitly, for $\varphi\in L^2(\Om)$,
\begin{equation*}
    P_s\varphi(y) := \begin{cases}
        \ \varphi(y)  &\text{in }\Om, \\
        \ \frac1{m_s(y)}\int_\Om\frac{\varphi(x)}{|x-y|^{N+2s}}\,dx &\text{in }\Om^c\setminus\partial\Om,
    \end{cases}
\end{equation*}
where $m_s(y):=\int_\Om|x-y|^{-N-2s}\,dx$. 

By Lemma~\ref{lem:neumann-ext} and \eqref{eq:B-H1}, for a.e.\ $t \in (0,T)$, we have 
\begin{equation}
\label{eq:Ps-energy}
    \mathcal B_s(P_su(t))\le\mathcal B_s(\bar u(t))\le\|\bar u(t)\|^2_{H^1(\R^N)}<\infty,
\end{equation}
so that $ P_su(t)\in H^s(\qo)$.

Furthermore, we define the \emph{extension mismatch}:
\begin{equation*}
    e_s(t):=\bar u(t)-P_su(t).
\end{equation*}
Since $\bar u(t)=u(t)$ in $\Om$, for every $y\in\Om^c\setminus\partial\Om$ we have
\begin{equation}
\label{eq:Nsub-mismatch}
\begin{split}
    \mathcal N_s\bar u(t)(y)&=C(N,s)\Big(m_s(y)\,\bar u(t)(y)-\int_\Om\frac{u(t)(x)}{|x-y|^{N+2s}}\,dx\Big)\\
    &=C(N,s)\,m_s(y)\,e_s(t)(y).
\end{split}
\end{equation}

\subsection{Main result}
Recall that $s_*$ is the constant provided by Proposition \ref{prop:nonloc_poinc}. The main result of this section reads as follows.
\begin{thm}
\label{thm:rate}
Suppose that the assumptions of Sections \ref{sec:preliminaries} and \ref{subsec:rate-setting} on $\Om$, $F$ and $u_0$ hold. For $s\in [s_*,1)$ let 
\begin{itemize}
    \item $(u_s,w_s,\xi_s)$ be a weak solution
    of the nonlocal Cahn--Hilliard problem \eqref{main_prob} with $\mathcal{L}_{J_s}=(-\Delta)^s$ in the sense of Definition~\ref{def_s_weak_sol},
    \item $(u,w,\xi)$ be a weak solution of the local Cahn--Hilliard problem \eqref{loc-problem-A} with $\mathbb A=\operatorname{Id}$ in the sense of Definition~\ref{def_local_weak_sol}, satisfying~\eqref{eq:u-H3}.
\end{itemize}
Let $s_1\in(1/2,1)$. Then there exist $s_2\in[\max\{s_1,s_*\},1)$ and a constant $C>0$, depending only on $N$, $\Omega$, $s_1$, $T$ and $C_\pi$, such that, for every $s\in[s_2,1)$,
\begin{equation}
\sup_{t\in[0,T]}\|u_s(t)-u(t)\|^2_*+\int_0^T\mathcal B_s\big(u_s(t)-P_su(t)\big)\,dt\le C(1-s)^2\,\|u\|^2_{L^2(0,T;H^3(\Omega))}.
\label{eq:rate}
\end{equation}
In particular,
\begin{equation}
    \|u_s-u\|_{C([0,T];[H^1(\Omega)]')}\le C(1-s)\,\|u\|_{L^2(0,T;H^3(\Omega))}.
\end{equation}
 Moreover,
\begin{equation}
\int_0^T\mathcal B_s\big(u_s(t)-\bar u(t)\big)\,dt\le C(1-s)\,\|u\|^2_{L^2(0,T;H^3(\Omega))} ,
\label{eq:rate-ubar}
\end{equation}
and the order $1-s$ in \eqref{eq:rate-ubar} cannot be improved in general (see Remark~\ref{rem:sharp-ubar}).
\end{thm}
Since the proof of this theorem requires some preliminary results, we postpone it to Section \ref{sec:proof-of-rate}.

It is worth noting that the dissipation term in the error estimate \eqref{eq:rate} also yields a convergence rate in $L^2(0,T;L^2(\Omega))$. More precisely, the following holds.
\begin{cor}
\label{cor:rate-L2}
Under the assumptions of Theorem~\ref{thm:rate}, for every $s\in[s_2,1)$,
\[
\|u_s-u\|_{L^2(0,T;L^2(\Omega))}\le C(1-s)\,\|u\|_{L^2(0,T;H^3(\Omega))}.
\]
\end{cor}

\begin{proof}
For a.e.\ $t\in(0,T)$ let $V_s(t):=u_s(t)-P_su(t)$, which belongs to $H^s(\qo)$ by \eqref{eq:Ps-energy} and coincides with $u_s(t)-u(t)$ in $\Om$. Since $m(u_s(t)-u(t))=0$ and $s\ge s_2\ge s_*$, Proposition~\ref{prop:nonloc_poinc} and Lemma~\ref{lem:CNs} give
\[
\begin{split}
    \|u_s(t)-u(t)\|^2_{L^2(\Omega)}&\le C_P(1-s)[V_s(t)]^2_{H^s(\qo)} =\frac{2C_P(1-s)}{C(N,s)}\,\mathcal B_s(V_s(t)) \le\ C\,\mathcal B_s(V_s(t)).
\end{split}
\]
Integrating in time and using~\eqref{eq:rate}, we get the claim.
\end{proof}

\subsection{Interior estimate}
\label{subsec:interior}
In this subsection we estimate the rate at which $(-\Delta)^s\psi$ converges to $-\Delta\psi $ as $s\to1^-$ for functions $\psi\in H^3(\R^N)$. Since both operators can be fully described by their Fourier multipliers, the proof reduces to an elementary inequality between their symbols. We recall that the unitary Fourier transform of
$u\in L^2(\R^N)$ is
\[
    \widehat u(\zeta):=(2\pi)^{-N/2}\int_{\R^N}u(x)e^{-i\zeta\cdot x}\,dx,
\]
for which Plancherel's identity reads $\|\widehat u\|_{L^2(\R^N)}=\|u\|_{L^2(\R^N)}$.

\begin{lemma}
\label{lem:interior}
There exists a constant $C_N>0$, depending only on $N$, such that for every $s\in\left[\tfrac12,1\right)$ and every
$\psi\in H^3(\mathbb R^N)$,
\begin{equation}
    \big\|(-\Delta)^s\psi-(-\Delta)\psi\big\|_{L^2(\mathbb R^N)}\le C_N(1-s)\,\|\psi\|_{H^3(\mathbb R^N)}.    
\end{equation}
\end{lemma}
\begin{proof}
    By Plancherel's identity, it suffices to show that there exists a constant $K>0$ such that
    \begin{equation}
    \big(r^{2s}-r^2\big)^2\le K^2(1-s)^2(1+r^2)^3\quad\text{for all }r\ge0,\ s\in\left[\tfrac12,1\right).
    \label{eq:symbol-bound}
    \end{equation}
    Indeed, if this holds, 
    \begin{equation*}
        \|(-\Delta)^s\psi-(-\Delta)\psi\|_{L^2(\R^N)}^2=\int_{\mathbb R^N}(|\zeta|^{2s}-|\zeta|^2)^2|\widehat\psi(\zeta)|^2\,d\zeta
    \le K^2(1-s)^2\int_{\R^N}(1+|\zeta|^2)^3|\widehat\psi(\zeta)|^2\,d\zeta
    \end{equation*}
    and the last integral is controlled up to a constant by $\|\psi\|_{H^3(\mathbb R^N)}^2$. We prove \eqref{eq:symbol-bound} by splitting into $r\in[0,1]$ and $r>1$. 

    \emph{Case $r\in[0,1]$.} Assume $r\in(0,1]$; for $r=0$ the statement is obvious. Since $1-e^{-x}\le x$ for $x\ge0$, choosing $x:=2(1-s)\log(1/r)\ge0$ we get
    \[
    0\le r^{2s}-r^2=r^{2s}\big(1-r^{2(1-s)}\big)\le r^{2s}\cdot2(1-s)\log(1/r).
    \]
    Since $s\ge\tfrac12$ and $r\in[0,1]$, we have $r^{2s}\le r$, so $r^{2s}\log(1/r)\le r\log(1/r)\le e^{-1}$
    (note that the maximum of $r\mapsto r\log(1/r)$ on $(0,1]$ is attained at $r=1/e$). Hence
    $0\le r^{2s}-r^2\le 2e^{-1}(1-s)$ on $[0,1]$, so $(r^{2s}-r^2)^2\le4e^{-2}(1-s)^2\le4e^{-2}(1-s)^2(1+r^2)^3$.
    
    \emph{Case $r>1$.} By the mean value theorem applied to $\sigma\mapsto r^{2\sigma}$, there exists $\theta\in(s,1)$ such that $r^2-r^{2s}=(1-s)\cdot2r^{2\theta}\log r$. Since $r>1$ and $\theta<1$, we have $r^{2\theta}\le r^2$, so that $0\le r^2-r^{2s}\le2(1-s)r^2\log r$ and, as $\sup_{r\ge1}\log^2(r)/(1+r^2)=:C_0<\infty$, we get
    \[
    (r^2-r^{2s})^2\le4(1-s)^2r^4\log^2r\le4C_0(1-s)^2r^4(1+r^2)\le4C_0(1-s)^2(1+r^2)^3.
    \]
   Taking $K^2:=\max(4e^{-2},4C_0)$ completes the proof of \eqref{eq:symbol-bound}.
\end{proof}

\begin{remark}
    For $\psi\in H^2(\R^N)$, Plancherel's identity gives
    \begin{equation}
    \big\|(-\Delta)^s\psi-(-\Delta)\psi\big\|^2_{L^2(\R^N)}=\int_{\R^N}\big(|\zeta|^2-|\zeta|^{2s}\big)^2|\widehat\psi(\zeta)|^2\,d\zeta.
    \label{eq:interior-plancherel}
    \end{equation}
    For every $\zeta$ the integrand in~\eqref{eq:interior-plancherel} tends to zero as $s\to1^-$ and it is bounded by $4(1+|\zeta|^2)^2|\widehat\psi(\zeta)|^2$.
    Since $\psi\in H^2(\R^N)$, the dominated convergence theorem gives $\|(-\Delta)^s\psi-(-\Delta)\psi\|_{L^2(\R^N)}\to0$ as $s\to1^-$. This is the analogue,
    for the fractional Laplacian, of the first statement of \cite[Lemma~3.1]{ABE_HUR_2024}, which is proved there for integrable kernels.
\end{remark}

The previous lemma shows that the regularity $\psi\in H^3(\R^N)$ is sufficient for the difference $(-\Delta)^s\psi-(-\Delta)\psi$ to be of order $1-s$ in $L^2(\R^N)$. Note that the proof of the lemma works also for $\psi\in H^{2+\delta}(\R^N)$ with $\delta>0$, with a constant depending on $\delta$ as well. Indeed, it suffices to notice that, for any $\delta>0$,
    \begin{equation*}
        \sup_{r\ge1}\frac{\log^2(r)}{1+r^\delta}=:C_\delta<\infty.
    \end{equation*}
\begin{remark}[Optimality of the rate]
    \label{rem:interior_optimal}
    The rate of convergence provided by the previous lemma is optimal. Indeed, for every $\zeta\neq 0$, it holds that $(1-s)^{-1}(|\zeta|^{2s}-|\zeta|^2)\to -2|\zeta|^2\log|\zeta|$. Hence, for every $\psi$ in the Schwartz space $\mathcal{S}(\R^N)$, $\psi\neq 0,$ we have by Fatou's lemma:
    \begin{equation*}
        \liminf_{s\to1^-}\frac{\|(-\Delta)^s\psi-(-\Delta)\psi\|_{L^2(\R^N)}}{1-s}\ge2\,\big\|\,|\zeta|^2\log|\zeta|\,\widehat\psi\,\big\|_{L^2(\R^N)}>0.
    \end{equation*}
\end{remark}
If $\psi\in H^2(\R^N)$, even though convergence still occurs, no rate of convergence can be established. Indeed, by Plancherel's identity we have, for every $s<1$,
\begin{equation}
    \label{eq:deltanormbound}
    \big\|(-\Delta)^s-(-\Delta)\big\|_{\mathcal L(H^2(\R^N),L^2(\R^N))}=\sup_{r\ge0}\frac{|r^2-r^{2s}|}{1+r^2}=1.
\end{equation}
Let now $\omega:[\frac12,1)\to(0,\infty)$
be nonincreasing with $\omega(s)\to0$ as $s\to1^-$. If we had
$\sup_{s}\omega(s)^{-1}\|(-\Delta)^s\psi-(-\Delta)\psi\|_{L^2}<\infty$ for every $\psi\in H^2(\R^N)$, the
uniform boundedness principle (see, e.g., \cite[Theorem~2.2]{BRE_2011}) would give
$\|(-\Delta)^s-(-\Delta)\|_{\mathcal L(H^2,L^2)}\le C\omega(s)\to0$, which is impossible by \eqref{eq:deltanormbound}.

However, the estimates in the proof of the previous lemma yield the following characterization of the functions $\psi\in H^2(\R^N)$ for which the rate $1-s$ is attained.
\begin{cor}
\label{cor:sharp-interior}
     Let $\psi\in H^2(\R^N)$. Then
    \begin{equation}
        \label{eq:sharp-int-cond-1}
        \limsup_{s\to1^-}\frac{\|(-\Delta)^s\psi-(-\Delta)\psi\|_{L^2(\R^N)}}{1-s}<\infty
    \end{equation}
    if and only if 
    \begin{equation}
        \label{eq:sharp-int-cond-2}
        \int_{\{|\zeta|\ge2\}}|\zeta|^4\log^2|\zeta|\,|\widehat\psi(\zeta)|^2\,d\zeta<\infty,
    \end{equation}
    and in this case
    \begin{equation}
        \label{eq:sharp-int-cond-equality}
        \lim_{s\to1^-}\frac{\|(-\Delta)^s\psi-(-\Delta)\psi\|_{L^2(\R^N)}}{1-s}=2\,\big\|\,|\zeta|^2\log|\zeta|\,\widehat\psi\,\big\|_{L^2(\R^N)}.
    \end{equation}
\end{cor}
\begin{proof}
    For $s\in[\frac12,1)$ and $\zeta\in\R^N$ set
    \[
    q_s(\zeta):=\frac{|\zeta|^2-|\zeta|^{2s}}{1-s},\quad q(\zeta):=2|\zeta|^2\log|\zeta|\quad(\zeta\ne0).
    \]
    By Plancherel's identity,
    \begin{equation}
    \frac{\|(-\Delta)^s\psi-(-\Delta)\psi\|^2_{L^2(\R^N)}}{(1-s)^2}=\int_{\R^N}q_s(\zeta)^2\,|\widehat\psi(\zeta)|^2\,d\zeta.
    \label{eq:interior-qs}
    \end{equation}
    For every $\zeta\ne0$ we have $q_s(\zeta)\to q(\zeta)$ as $s\to1^-$. Assume \eqref{eq:sharp-int-cond-1}. By Fatou's lemma
    and~\eqref{eq:interior-qs},
    \[
    4\int_{\{|\zeta|>1\}}|\zeta|^4\log^2|\zeta|\,|\widehat\psi(\zeta)|^2\,d\zeta
    \le\int_{\R^N}q(\zeta)^2|\widehat\psi(\zeta)|^2\,d\zeta
    \le\liminf_{s\to1^-}\int_{\R^N}q_s(\zeta)^2|\widehat\psi(\zeta)|^2\,d\zeta<\infty.
    \]
    Conversely, assume \eqref{eq:sharp-int-cond-2}.
    In the proof of Lemma~\ref{lem:interior} we have shown that, for every $s\in[\frac12,1)$, $ 0\le|\zeta|^{2s}-|\zeta|^2\le2e^{-1}(1-s)$ if $0<|\zeta|\le1$, while $ 0\le|\zeta|^2-|\zeta|^{2s}\le2(1-s)|\zeta|^2\log|\zeta|$ if $|\zeta|>1$.
    Hence $q_s^2|\widehat\psi|^2\le g$ for every $s\in[\frac12,1)$, where
    \[
    g(\zeta):=4e^{-2}\,|\widehat\psi(\zeta)|^2\,\mathbf 1_{\{|\zeta|\le1\}}+4|\zeta|^4\log^2|\zeta|\,|\widehat\psi(\zeta)|^2\,\mathbf 1_{\{|\zeta|>1\}}.
    \]
    The function $g$ is integrable, since $\widehat\psi\in L^2(\R^N)$ and we are assuming \eqref{eq:sharp-int-cond-2}. In particular,
    \eqref{eq:interior-qs} gives
    $(1-s)^{-1}\|(-\Delta)^s\psi-(-\Delta)\psi\|_{L^2}\le\|g\|^{1/2}_{L^1}$ for every $s\in[\frac12,1)$,
    so that \eqref{eq:sharp-int-cond-1} holds. Moreover, the dominated
    convergence theorem applied to~\eqref{eq:interior-qs} yields
    \[
    \lim_{s\to1^-}\frac{\|(-\Delta)^s\psi-(-\Delta)\psi\|^2_{L^2(\R^N)}}{(1-s)^2}
    =\int_{\R^N}q(\zeta)^2|\widehat\psi(\zeta)|^2\,d\zeta
    =4\,\big\|\,|\zeta|^2\log|\zeta|\,\widehat\psi\,\big\|^2_{L^2(\R^N)},
    \]
    and the proof is complete.
\end{proof}
\subsection{Boundary estimates}
\label{subsec:boundary}
Proposition \ref{prop:Ns-L2} of the present section provides a rate of convergence for the nonlocal normal derivative $\mathcal{N}_s$ as $s\to 1^-$. Throughout this subsection, $s_1\in(\frac12,1)$ is fixed, $s\in \left[s_1,1\right)$, and $C$ denotes a positive constant depending only on $N$, $\Om$, $R$ and $s_1$, whose value may change from line to line.

We start with some orthogonality properties of the nonlocal normal derivative $\mathcal N_s$.

\begin{remark}
\label{rem:neumann-orth}
Let $V, e\in H^s(\qo)$ with $e=0$ a.e.\ in $\Omega$. Since the integrand of $\mathcal B_{J_s}(V,e)$ vanishes on $\Omega\times\Omega$, the symmetry assumption~\ref{K1} on $J_s$ gives
\begin{equation}
\label{eq:B-vanishing}
\mathcal B_{J_s}(V,e)=\int_{\Omega^c}e(y)\int_\Omega\big(V(y)-V(x)\big)J_s(x,y)\,dx\,dy=\int_{\Omega^c}e(y)\,\mathcal N_{J_s}V(y)\,dy.
\end{equation}
We point out two consequences.
\begin{enumerate}[label=\textup{(\alph*)}]
\item If $W\in H^s(\qo)$ satisfies $\mathcal N_{J_s}W=0$ a.e.\ in $\Omega^c$, then $\mathcal B_{J_s}(W,e)=0$, and therefore
\[
\mathcal B_{J_s}(W+e)=\mathcal B_{J_s}(W)+\mathcal B_{J_s}(e).
\]
\item Choosing $V=e$ in \eqref{eq:B-vanishing}, and noting that $\mathcal N_{J_s}e(y)=e(y)\int_\Omega J_s(x,y)\,dx$, we get
\[
\mathcal B_{J_s}(e)=\int_{\Omega^c}e(y)\,\mathcal N_{J_s}e(y)\,dy=\int_{\Omega^c}e(y)^2\Big(\int_\Omega J_s(x,y)\,dx\Big)dy.
\]
\end{enumerate}
\end{remark}

We now collect some geometric facts about $\partial\Omega$, which will be used in the proof of Proposition~\ref{prop:Ns-L2}. For $y\in\Om^c$ we set $d_y:=\mathrm{dist}(y,\partial\Om)$. Recall that $m_s(y)=\int_\Omega|x-y|^{-N-2s}\,dx$ (see Section~\ref{subsec:rate-neumann-ext}).

Since $\partial\Omega$ is compact and of class $C^2$, there exists $r_0\in(0,\min\{1,R/2\}]$ with the following properties (see~\cite[Section~14.6]{GIL_TRU_01}):
\begin{enumerate}[label=\textup{(G\arabic*)}]
\item\label{G1} the map $\Phi(z,\tau):=z+\tau n(z)$ is a $C^1$-diffeomorphism of $\partial\Omega\times(-r_0,r_0)$ onto $\{y\in\R^N:\ \operatorname{dist}(y,\partial\Omega)<r_0\}$. Moreover, for $\tau\in(0,r_0)$ and $y=\Phi(z,\tau)$, we have $y\in\Omega^c$ and $d_y=\tau$. We denote by $\bar z_y$ the unique point of $\partial\Omega$ with $|y-\bar z_y|=d_y$. Finally, the change of variables $y=\Phi(z,\tau)$ has Jacobian $J$ with $\frac12\le J\le2$;
\item\label{G2} $B_{r_0}(z-r_0n(z))\subset\Omega$ for every $z\in\partial\Omega$, and there exists a constant $K>0$ such that 
\begin{equation*}
    |n(z)-n(z')|\le K|z-z'| \quad \text{for all } z,z'\in\partial\Omega.
\end{equation*}
\end{enumerate}

Furthermore, $\partial\Om$ satisfies the upper Ahlfors regularity condition of dimension $N-1$, i.e., there exists a constant $A=A(\Om)>0$ such that
\begin{equation}\label{eq:surface-balls}
    \mathcal H^{N-1}\big(\partial\Om\cap B_r(z)\big)\le A\,r^{N-1} \quad\text{for every }z\in\partial\Om \text{ and }r>0.
\end{equation}
For $\varrho>0$ we set 
\begin{equation*}
    \mathcal{S}_\varrho :=\{y\in\Om^c\cap B_R  \ | \  d_y\le \varrho\}.
\end{equation*}
Since $r_0\le R/2$ and $\Om\subset B_{R/4}$, for $t<r_0$ the set $\mathcal{S}_t \setminus \partial\Om$ is contained in the image of $\partial\Om\times(0,t]$ under $\Phi$. 
By \ref{G1}, 
\begin{equation*}
    |\mathcal{S}_t|\leq 2\mathcal H^{N-1}(\partial\Om) t \quad \text{for } t<r_0,
\end{equation*}
while for $t\ge r_0$ we simply have $|\mathcal S_t|\le|B_R|\le(|B_R|/r_0)\,t$. Hence,
\begin{equation}
    \label{eq:geom}
    |\mathcal S_t|\le C_{\mathcal S}\,t\quad\text{for every }t>0,\quad C_{\mathcal S}:=\max\Big\{2\mathcal H^{N-1}(\partial\Om),\frac{|B_R|}{r_0}\Big\}.
\end{equation}

Finally, there exists a constant $c_m=c_m(N,\Om,R)>0$ such that
\begin{equation}
    \label{eq:msbound}
    m_s(y)\ge c_m\,d_y^{-2s}\quad\text{for every }y\in\Om^c\cap B_R\text{ with }d_y>0.
\end{equation}
Indeed, let $\bar z\in\partial\Om$ be a nearest point to $y$, $\rho:=\min\{r_0,d_y\}$ and $B:=B_\rho(\bar z-\rho\,n(\bar z))$. By~\ref{G2}, $B\subset B_{r_0}(\bar z-r_0\,n(\bar z))\subset\Om$, and every $x\in B$ satisfies $|x-y|\le|x-\bar z|+|\bar z-y|<2\rho+d_y\le3d_y$. Hence, denoting by $\omega_N$ the volume of the unit ball of $\R^N$,
\[
    m_s(y)\ge\int_B|x-y|^{-N-2s}\,dx\ge\omega_N\rho^N(3d_y)^{-N-2s}\ge\omega_N3^{-N-2}\,\rho^Nd_y^{-N-2s}.
\]
If $d_y\le r_0$, then $\rho=d_y$ and $\rho^Nd_y^{-N}=1$. If $d_y>r_0$, then $\rho=r_0$ and, since $d_y<2R$ (recall that $\partial\Om\subset B_{R/4}$), we have $\rho^Nd_y^{-N}\ge(r_0/2R)^N$. Since $r_0<2R$, in both cases \eqref{eq:msbound} holds with $c_m:=\omega_N3^{-N-2}(r_0/2R)^N$ (cf.~\cite[Lemma~2.1]{ABA_2020}).

The lower bound~\eqref{eq:msbound} yields the following $L^2$ estimate for $P_s$, uniform in $s\in[s_1,1)$, which will be used, together with Proposition~\ref{prop:Ns-L2}, to control the boundary term in the proof of Theorem~\ref{thm:rate}. 

Let $M$ denote the centered Hardy--Littlewood maximal operator on $\R^N$,
\[
Mf(y):=\sup_{r>0}\frac1{|B_r|}\int_{B_r(y)}|f(x)|\,dx,\quad f\in L^1_{\mathrm{loc}}(\R^N).
\]

\begin{lemma}
\label{lem:Ps-L2}
There exists a constant $C>0$, independent of $s\in[s_1,1)$, such that
\begin{equation*}
    \|P_sv\|_{L^2(\Om^c\cap B_R)}\le C\,\|v\|_{L^2(\Om)},
\end{equation*}
for every $v\in L^2(\Om)$ and every $s\in[s_1,1)$.
\end{lemma}
\begin{proof}
Fix $v\in L^2(\Om)$ and denote by $v\mathbf 1_\Om$ its zero extension to $\R^N$. Since $|\partial\Om|=0$, it suffices to estimate $P_sv(y)$ for $y\in\Om^c\cap B_R$ with $d_y>0$. Fix such a $y$, set $d:=d_y$ and, for every $k\in\mathbb N_0$, let
\begin{equation*}
    A_k:=\{x\in\Om  \ | \  2^kd\le|x-y|<2^{k+1}d\}.
\end{equation*}
Note that $A_k\subset B_{2^{k+1}d}(y)$ for every $k\in\mathbb N_0$, and $\Om\subset\bigcup_{k\ge0}A_k$ because $|x-y|\ge d$ for every $x\in\Om$. 
Thus, we can estimate:
\begin{align*}
\int_\Om\frac{|v(x)|}{|x-y|^{N+2s}}\,dx&\le\sum_{k\in \mathbb N_0}(2^kd)^{-N-2s}\int_{B_{2^{k+1}d}(y)}|v|\mathbf 1_\Om\,dx\\
&\le\omega_N2^Nd^{-2s}\sum_{k\in \mathbb N_0}2^{-2sk}M(v\mathbf 1_\Om)(y)\le2^{N+1}\omega_N\,d^{-2s}M(v\mathbf 1_\Om)(y),
\end{align*}
since $2s\ge1$ gives $\sum_{k\ge0}2^{-2sk}\le2$. Dividing by $m_s(y)$ and using~\eqref{eq:msbound}, we get
\[
|P_sv(y)|\le P_s|v|(y)\le\frac{2^{N+1}\omega_N}{c_m}\,M(v\mathbf 1_\Om)(y).
\]
Therefore, by the boundedness of $M$ on $L^2(\R^N)$ (see~\cite[Chapter~I, Theorem~1]{STE_1970}),
\[
\|P_sv\|_{L^2(\Om^c\cap B_R)}\le\frac{2^{N+1}\omega_N}{c_m}\,\|M(v\mathbf 1_\Om)\|_{L^2(\R^N)}\le C\,\|v\|_{L^2(\Om)}.\qedhere
\]
\end{proof}

Exploiting the previous results, we are now able to prove that the Sobolev extension of a function $\varphi$ satisfying the local Neumann condition $\partial_n\varphi=0$ almost satisfies the nonlocal one, in the sense that the nonlocal normal derivative $\mathcal N_s\bar\varphi$ vanishes in $L^2(\Om^c\cap B_R)$ as $s\to1^-$, with rate $1-s$.
\begin{prop}
\label{prop:Ns-L2}
There exists a constant $C>0$, depending only on $N$, $\Om$, $R$ and $s_1$, such that for every $s\in[s_1,1)$ and every $\varphi\in H^3(\Om)$ with $\partial_n\varphi=0$ on $\partial\Om$, the extension $\bar\varphi$, defined as in \eqref{eq:sob-ext}, satisfies
\[
\|\mathcal N_s\bar\varphi\|_{L^2(\Om^c\cap B_R)}\le C(1-s)\,\|\varphi\|_{H^3(\Om)}.
\]
\end{prop}

\begin{proof}
Since $N\le3$, the Sobolev embeddings and the boundedness of $E$ give
\begin{equation}\label{eq:sob-emb}
\|\nabla\bar\varphi\|_{L^\infty(\R^N)}+\|D^2\bar\varphi\|_{L^2(\R^N)}+\|D^2\bar\varphi\|_{L^6(\R^N)}\le C\|\varphi\|_{H^3(\Om)}.
\end{equation}
Set $H:=|D^2\bar\varphi|\in L^2(\R^N)\cap L^6(\R^N)$. Taylor's formula with integral remainder gives
\begin{equation}\label{eq:taylor}
\big|\bar\varphi(x)-\bar\varphi(y)-\nabla\bar\varphi(y)\cdot(x-y)\big|\le|x-y|^2\int_0^1 H\big(y+\tau(x-y)\big)\,d\tau \quad \text{for a.e.\ $x,y\in\R^N$.}
\end{equation}
Moreover, integrating $\nabla\bar\varphi$ along the segment from $z\in\partial\Om$ to $\Phi(z,d)=z+dn(z)$ we obtain
\begin{equation}\label{eq:ftc-normal}
\big|\nabla\bar\varphi(\Phi(z,d))-\nabla\bar\varphi(z)\big|\le\int_0^dH(\Phi(z,\tau))\,d\tau
\end{equation}
for $\mathcal H^{N-1}$-a.e.\ $z\in\partial\Om$ and every $d\in(0,r_0)$. 

Fix $y\in\Om^c\cap B_R$ with $d_y>0$, and for $x\in\Om$ set $\mathcal R(x,y):=\bar\varphi(x)-\bar\varphi(y)-\nabla\bar\varphi(y)\cdot(x-y)$. Then,
\[
\mathcal N_s\bar\varphi(y)=\underbrace{-C(N,s)\int_\Om \nabla\bar\varphi(y)\cdot\frac{x-y}{|x-y|^{N+2s}}\,dx}_{=:I(y)}\ \underbrace{-\,C(N,s)\int_\Om\frac{\mathcal R(x,y)}{|x-y|^{N+2s}}\,dx}_{=:II(y)}.
\]
We estimate each summand separately.

\textit{Estimate of $II$.} 
If $y+h\in\Om$, we have $d_y\le|h|<2R$, and so $y\in \mathcal{S}_{|h|}$. By \eqref{eq:taylor},
\[
|II(y)|\le C(N,s)\int_0^1\!\!\int_{\{|h|<2R\}}|h|^{2-N-2s}\,\mathbf 1_{\mathcal{S}_{|h|}}(y)\,H(y+\tau h)\,dh\,d\tau.
\]
Now, taking the $L^2(\Om^c\cap B_R)$-norm and applying Minkowski's inequality, Hölder's inequality with $\frac12=\frac13+\frac16$ and Lemma~\ref{lem:CNs}, we get
\[
\|II\|_{L^2(\Om^c\cap B_R)}\le c_N(1-s)\,\|H\|_{L^6(\R^N)}\int_{\{|h|<2R\}}|h|^{2-N-2s}\,|\mathcal S_{|h|}|^{1/3}\,dh.
\]
By~\eqref{eq:geom}, passing to polar coordinates, the last integral is bounded by $C\int_0^{2R}r^{\frac43-2s}\,dr\le C$, uniformly in $s\in[s_1,1)$. Together with~\eqref{eq:sob-emb}, this gives 
\begin{equation*}
    \|II\|_{L^2(\Om^c\cap B_R)}\le C(1-s)\|\varphi\|_{H^3(\Om)}.
\end{equation*}

\textit{Estimate of $I$.} 
For every $y\notin\overline\Om$, the function $x\mapsto|x-y|^{2-N-2s}$ is smooth on $\Om$, and 
\begin{equation*}
    \nabla_x|x-y|^{2-N-2s}=-(N+2s-2)|x-y|^{-N-2s}(x-y).
\end{equation*}
Therefore, the divergence theorem gives
\begin{equation}
    \begin{split}
        I(y) &= \frac{C(N,s)}{N+2s-2}\int_{\Om}  \nabla\bar \varphi(y) \cdot \nabla_x |x-y|^{2-N-2s}dx \\
        &=\frac{C(N,s)}{N+2s-2}\int_{\partial\Om}|z-y|^{2-N-2s}\,\nabla\bar\varphi(y)\cdot n(z)\,d\mathcal H^{N-1}(z).
    \end{split}
\end{equation}
Let $y\in \mathcal{S}_{r_0}$ and $\bar z:=\bar z_y$. Using the Neumann condition at $\bar z$, we write
\[
\nabla\bar\varphi(y)\cdot n(z)=\big(\nabla\bar\varphi(y)-\nabla\bar\varphi(\bar z)\big)\cdot n(\bar z)+\nabla\bar\varphi(y)\cdot\big(n(z)-n(\bar z)\big).
\]
Note that \ref{G2} and the definition of $\bar z$ yield
\begin{equation*}
    |n(z)-n(\bar z)| \leq K |z-\bar z|  \leq K(|z-y|+d_y)\le2K|z-y|.
\end{equation*}
Hence, we can estimate
\begin{align*}
    |I(y)|\le \frac{C(N,s)}{N+2s-2} \Bigg( &\int_{\partial\Om}|z-y|^{2-N-2s}\,|\nabla\bar\varphi(y)-\nabla\bar\varphi(\bar z)|\,d\mathcal H^{N-1}(z)\\
    &+2K\int_{\partial\Om}|z-y|^{3-N-2s}\,|\nabla\bar\varphi(y)|\,d\mathcal H^{N-1}(z) \Bigg).
\end{align*}
For every $k\in \mathbb N_0$, let 
\begin{equation*}
    D_{k}:=\{z\in\partial\Om \ | \ 2^kd_y\le|z-y|<2^{k+1}d_y\},
\end{equation*}
and observe that the union of the $D_k$ covers $\partial\Om$. Moreover, as $D_k\subset B_{2^{k+2}d_y}(\bar z)$, \eqref{eq:surface-balls} gives $\mathcal H^{N-1}(D_k)\le A(2^{k+2}d_y)^{N-1}$. Thus,
\begin{align*}
\int_{\partial\Om}|z-y|^{2-N-2s}\,d\mathcal H^{N-1}(z)& \leq \sum_{k \in \mathbb N_0} \int_{D_k} (2^k d_y)^{2-N-2s} \,d\mathcal H^{N-1}(z) \\
&\leq \sum_{k \in \mathbb N_0} (2^k d_y)^{2-N-2s} A (2^{k+2} d_y)^{N-1} \\
&\le4^{N-1}A\,d_y^{1-2s}\sum_{k \in \mathbb N_0}2^{-k(2s-1)}\le C\,d_y^{1-2s}.
\end{align*}
Furthermore, $D_k\ne\emptyset$ only if $2^k d_y \leq \abs{z-y} < 2R$, thus for at most $1+\log(2R/d_y)$ values of $k$, and each annulus $D_k$ contributes at most $4^{N-1}A(2^kd_y)^{2-2s}\le C$. Consequently, we have
\begin{equation*}
    \int_{\partial\Om}|z-y|^{3-N-2s}\,d\mathcal H^{N-1}(z)\le C\left(1+\log\frac{2R}{d_y}\right),
\end{equation*}
and so,
\[
|I(y)|\le C(1-s)\left[d_y^{1-2s}\big|\nabla\bar\varphi(y)-\nabla\bar\varphi(\bar z)\big|+\|\nabla\bar\varphi\|_{L^\infty(\mathbb R^N)}\left(1+\log\frac{2R}{d_y}\right)\right].
\]
Since $y=\Phi(\bar z,d_y)$ and $d_y<r_0\le1$, \eqref{eq:ftc-normal} gives, for a.e.\ $y\in \mathcal{S}_{r_0}$,
\[
d_y^{1-2s}\big|\nabla\bar\varphi(y)-\nabla\bar\varphi(\bar z)\big|\le\operatorname{H}_{\text{av}}(\bar z,d_y),
\]
where
\[
\operatorname{H}_{\text{av}}(z,r):=\frac1{r}\int_0^{r}H(\Phi(z,\tau))\,d\tau.
\]
By \ref{G1} and Hardy's inequality \cite[Theorem~327]{HAR_LIT_POL_1952},
\begin{align*}
\int_{\mathcal{S}_{r_0}}\operatorname{H}_{\text{av}}(\bar z_y,d_y)^2\,dy&\le2\int_{\partial\Om}\!\int_0^{r_0}\operatorname{H}_{\text{av}}(z,r)^2\,dr\,d\mathcal H^{N-1}(z)\\
&\le8\int_{\partial\Om}\!\int_0^{r_0}H(\Phi(z,\tau))^2\,d\tau\,d\mathcal H^{N-1}(z)\le16\,\|H\|^2_{L^2(\R^N)}.
\end{align*}
Moreover, 
\begin{equation*}
    \int_{\mathcal{S}_{r_0}} \left(1+\log\frac{2R}{d_y} \right)^2\,dy\le 2 \mathcal{H}^{N-1}(\partial \Om) \int_0^{r_0} \left(1+\log\frac{2R}{\tau} \right)^2 d \tau \leq C.
\end{equation*}
Thus, combining the bound on $|I(y)|$ with the last two estimates and with~\eqref{eq:sob-emb}, we get
\[
\|I\|_{L^2(\mathcal S_{r_0})}\le C(1-s)\big(\|H\|_{L^2(\R^N)}+\|\nabla\bar\varphi\|_{L^\infty(\R^N)}\big)\le C(1-s)\|\varphi\|_{H^3(\Om)}.
\]
It remains to estimate $I$ on $(\Om^c\cap B_R)\setminus \mathcal{S}_{r_0}$. If $d_y > r_0$, we have
\[
|I(y)|\le c_N(1-s)\|\nabla\bar\varphi\|_{L^\infty}\int_{\{r_0 \leq |h| \leq 2R\}}|h|^{1-N-2s}\,dh\le C(1-s)\|\varphi\|_{H^3(\Om)}.
\]
As $(\Om^c\cap B_R)\setminus\mathcal S_{r_0}$ has finite measure, taking the $L^2$-norm on it gives the required estimate. 

Finally, the splitting of $\Om^c\cap B_R$ into $\mathcal S_{r_0}$ and its complement, the estimates of $I$ on both sets and the estimate of $II$ on $\Om^c\cap B_R$ allow us to conclude that
\[
\|\mathcal N_s\bar\varphi\|_{L^2(\Om^c\cap B_R)}\le\|I\|_{L^2(\mathcal S_{r_0})}+\|I\|_{L^2((\Om^c\cap B_R)\setminus\mathcal S_{r_0})}+\|II\|_{L^2(\Om^c\cap B_R)}\le C(1-s)\,\|\varphi\|_{H^3(\Om)},
\]
where $C$ depends only on $N$, $\Om$, $R$ and $s_1$.
\end{proof}

\begin{remark}
\label{rem:boundary-holder}
If $\nabla\bar\varphi$ is $\alpha$-Hölder continuous in $B_R$ for some $\alpha\in \left(\frac12,1\right)$, the estimate requires neither \ref{G2} nor Hardy's inequality: using the Neumann condition at $z$, $\nabla\bar\varphi(y)\cdot n(z)=(\nabla\bar\varphi(y)-\nabla\bar\varphi(z))\cdot n(z)$, together with the dyadic decomposition above, provided that $s_1>\frac{1+\alpha}2$, one gets 
\begin{equation*}
    |I(y)|\le C(1-s)[\nabla\bar\varphi]_{C^{0,\alpha}(B_R)}\,d_y^{1+\alpha-2s} \quad \text{for } s\ge s_1,
\end{equation*}
 which is square integrable on $\Om^c\cap B_R$ uniformly in $s$, because $2+2\alpha-4s\ge2\alpha-2>-1$. This applies for $N=2$, where $H^3(\R^2)\hookrightarrow C^{1,\alpha}(\R^2)$ for every $\alpha<1$, and for $N=3$ under the stronger assumption $u\in L^2(0,T;H^{3+\varepsilon}(\Om))$, $\varepsilon>0$.
\end{remark}

\subsection{Proof of Theorem \ref{thm:rate}} \label{sec:proof-of-rate} 
For every $s\in [s_*,1)$, set $U_s:=u_s-\bar u$ and $W_s:=w_s-w$. By Definition \ref{def_s_weak_sol} and \eqref{eq:sob-ext}, $U_s\in H^s(Q_\Om)$ for a.e.\ $t\in(0,T)$ and $W_s\in L^2(0,T;H^1(\Om))$.
Recall that, since $u(t)\in H^3(\Om)$ for a.e.\ $t \in (0,T)$, equation \eqref{eq:weak-sol-loc-2} is satisfied in the strong sense, meaning that, for a.e.\ $t\in(0,T)$,
\begin{equation}
        \label{eq:strong-sol-rate-proof}
        w(t)=-\Delta u(t)+\xi(t)+\pi(u(t))\quad\text{a.e.\ in }\Omega.
\end{equation}
From \eqref{weak_eq_2} and Remark \ref{rem:weak-form}, we get that, for a.e.\ $t\in(0,T)$,
\begin{equation}
    \label{eq:weak-s-t}
    \int_\Omega w_s(t)\,v\,dx=\mathcal B_s(u_s(t),v)+\int_\Omega\big(\xi_s(t)+\pi(u_s(t))\big)v\,dx\quad\text{for every }v\in H^s(\qo).
\end{equation}
Taking $v=U_s(t)$ in \eqref{eq:weak-s-t} and subtracting from it \eqref{eq:strong-sol-rate-proof} multiplied by $U_s$ and integrated over $\Omega$, we get
\begin{equation} \label{eq:rate_eq_1}
    \begin{split}
        \int_\Omega W_s(t) U_s(t) \,dx &= \mathcal B_s(u_s(t),U_s(t)) +\int_\Omega\Delta u(t)\,U_s(t)\,dx\\
        & + \int_\Omega(\xi_s(t)-\xi(t))U_s(t)\,dx+\int_\Omega\big(\pi(u_s(t))-\pi(u(t))\big)U_s(t)\,dx.
    \end{split}
\end{equation}
By bilinearity, $\mathcal B_s(u_s,U_s)=\mathcal B_s(U_s)+\mathcal B_s(\bar u,U_s)$. Moreover, as $\bar u\in H^3(\R^N)$ we have that $(-\Delta)^s\bar u\in L^2(\R^N)$. Hence, we apply the Gauss--Green formula~\eqref{eq:gauss-green} to $\bar u$ and $U_s$ to obtain
\[
\mathcal B_s(\bar u(t),U_s(t))=\int_\Omega(-\Delta)^s\bar u(t)\,U_s(t)\,dx+\int_{\Omega^c}\mathcal N_s\bar u(t)\,U_s(t)\,dy \quad \text{for a.e.\ } t \in (0,T).
\]
Now, as $m(U_s(t))=0$, we can test \eqref{weak_eq_1} and \eqref{eq:weak-sol-loc-1} with $\mathcal FU_s(t)\in H^1_\perp(\Omega)$, subtract and get, for a.e.\ $t\in(0,T)$, that
\begin{equation*}
    \braket{\partial_tU_s(t),\mathcal FU_s(t)}_{[H^1(\Om)]'}=-\int_\Omega\nabla W_s(t)\cdot\nabla\mathcal FU_s(t)\,dx.
\end{equation*}
 The chain rule \eqref{chain_rule} together with the definition of the operator $\F$ (see Section \ref{sec:operator-F}) yields that
\begin{align}
    \label{eq:energy}
    \frac12\frac{d}{dt}\|U_s(t)\|^2_*=-\int_\Omega\nabla W_s(t)\cdot\nabla\mathcal FU_s(t)\,dx=-\int_\Om W_s(t) U_s(t)\,dx.
\end{align}
Setting $R_s:=(-\Delta)^s\bar u+\Delta u$, and combining \eqref{eq:rate_eq_1}, the Gauss--Green formula above and \eqref{eq:energy}, we obtain, for a.e.\ $t\in(0,T)$, the identity
\begin{equation}
\label{eq:energy-identity}
\begin{split}
\frac12\frac{d}{dt}\|U_s(t)\|^2_*&+\mathcal B_s(U_s(t))+\int_\Om(\xi_s(t)-\xi(t))U_s(t)\,dx+\int_\Om\big(\pi(u_s(t))-\pi(u(t))\big)U_s(t)\,dx\\
&=-\int_\Om R_s(t)\,U_s(t)\,dx-\int_{\Om^c}\mathcal N_s\bar u(t)\,U_s(t)\,dy.
\end{split}
\end{equation}
For a.e.\ $t\in(0,T)$ let
\[
V_s(t):=u_s(t)-P_su(t),
\]
which belongs to $H^s(\qo)$ by \eqref{eq:Ps-energy}. 

Notice that $u_s(t)=P_su_s(t)$ a.e.\ in $\Om^c$ and $P_su(t) = u(t)$ a.e.\ in $\Omega$. Therefore, by linearity of $P_s$,
\begin{equation*}
    \begin{split}
        V_s=u_s-u=U_s\ \text{ in }\Om &,\quad V_s=P_s(u_s-u)\ \text{ in }\Om^c,\\  \quad \mathcal N_sV_s=0\ \text{ a.e.\ in }\Om^c &,\quad U_s=V_s-e_s  \text{ in }\Om^c.
    \end{split}
\end{equation*}
Thus, by Remark~\ref{rem:neumann-orth}, we have
\begin{equation*}
\begin{split}
    \mathcal B_s(U_s)&=\mathcal B_s(V_s)+\mathcal B_s(e_s), \\
    -\int_{\Om^c}\mathcal N_s\bar u\,U_s\,dy&=-\int_{\Om^c}\mathcal N_s\bar u\;P_s(u_s-u)\,dy+\mathcal B_s(e_s).
\end{split}
\end{equation*}
Since $U_s=u_s-u$ in $\Omega$, $\xi_s\in\gamma(u_s)$, $\xi\in\gamma(u)$, $\gamma$ is monotone and $\pi$ is $C_\pi$-Lipschitz, we have 
\begin{equation*}
    \int_\Omega(\xi_s(t)-\xi(t))U_s(t)\,dx\ge0, \quad \int_\Omega(\pi(u_s(t))-\pi(u(t)))U_s(t)\,dx\ge-C_\pi\|U_s(t)\|^2_{L^2(\Omega)}.
\end{equation*}
Therefore,
\begin{equation}
\begin{split}
\frac12\frac{d}{dt}\|U_s(t)\|^2_*+\mathcal B_s(V_s(t))&\leq \Big|\int_{\Omega^c}\mathcal N_s\bar u(t)\,P_s(u_s(t)-u(t))\,dy\Big|\\
&+\Big|\int_\Omega R_s(t) U_s(t)\,dx\Big|+C_\pi\|U_s(t)\|^2_{L^2(\Omega)}.
\end{split}
\label{eq:diff-ineq}
\end{equation}
Since $\bar u=u$ in $\Om$, $R_s=(-\Delta)^s\bar u-(-\Delta)\bar u$ in $\Om$. By Lemma~\ref{lem:interior}, for every $s\in\left[\frac{1}{2},1\right)$ we have
\begin{equation*}
\begin{split}
    \Big|\int_\Omega R_s(t)U_s(t)\,dx\Big| &\le \|(-\Delta)^s\bar u(t)-(-\Delta)\bar u(t)\|_{L^2(\R^N)}\|U_s(t)\|_{L^2(\Omega)}\\
    &\le C_NC_E(1-s)\|u(t)\|_{H^3(\Omega)}\|U_s(t)\|_{L^2(\Omega)}.
\end{split}
\end{equation*}
We now claim that, for every $v\in L^2(\Om)$ and every $s\in[s_1,1)$,
\begin{equation}
\label{eq:bd-new}
\int_{\Om^c}|\mathcal N_s\bar u(t)|\,|P_sv|\,dy\le C(1-s)\,\|u(t)\|_{H^3(\Om)}\,\|v\|_{L^2(\Om)},
\end{equation}
with $C$ depending only on $N$, $\Om$, $R$ and $s_1$. 

\textit{Region $\Om^c\cap B_R$.} The Cauchy--Schwarz inequality, Proposition~\ref{prop:Ns-L2} and Lemma~\ref{lem:Ps-L2} give
\begin{equation*}
\begin{split}
    \int_{\Om^c\cap B_R}|\mathcal N_s\bar u(t)|\,|P_sv|\,dy &\le\|\mathcal N_s\bar u(t)\|_{L^2(\Om^c\cap B_R)}\|P_sv\|_{L^2(\Om^c\cap B_R)} \\
    &\le C(1-s)\|u(t)\|_{H^3(\Om)}\|v\|_{L^2(\Om)}.
\end{split}
\end{equation*}

\textit{Region $\Om^c\setminus B_R$.} The definition of the Sobolev extension \eqref{eq:sob-ext} yields $\bar u=0$; moreover, if $\abs{y}>R$  then $\frac34|y|\le|x-y|\le\frac54|y|$ for every $x\in\Om\subset B_{R/4}$. Hence, by Lemma~\ref{lem:CNs}, 
\begin{equation*}
    |\mathcal N_s\bar u(y)|\le c_N(1-s)\left(\frac34|y|\right)^{-N-2s}\|u(t)\|_{L^1(\Om)}, \quad |P_sv(y)|\le\left(\frac53\right)^{N+2}|\Om|^{-1}\|v\|_{L^1(\Om)},
\end{equation*}
so that
\[
\begin{split}
\int_{\Om^c\setminus B_R}|\mathcal N_s\bar u|\,|P_sv|\,dy&\le C(1-s)\|u(t)\|_{L^1(\Om)}\|v\|_{L^1(\Om)}\int_{\{|y|\ge R\}}|y|^{-N-2s}\,dy\\
&\le C(1-s)\|u(t)\|_{H^3(\Om)}\|v\|_{L^2(\Om)},
\end{split}
\]
where $C$ is independent of $s\in[\frac12,1)$. This proves \eqref{eq:bd-new}. Applying it with $v=u_s(t)-u(t)$, and combining it with the estimate of Lemma~\ref{lem:interior} and Young's inequality, we obtain
\[
\begin{split}
\Big|\int_\Omega R_s(t) U_s(t)\,dx\Big|&+\Big|\int_{\Omega^c}\mathcal N_s\bar u(t)\,P_s(u_s(t)-u(t))\,dy\Big|\\
&\le\|U_s(t)\|^2_{L^2(\Om)}+C(1-s)^2\|u(t)\|^2_{H^3(\Om)}.
\end{split}
\]
Hence, from \eqref{eq:diff-ineq} we deduce
\begin{equation*}
    \frac12\frac{d}{dt}\|U_s(t)\|^2_*+\mathcal B_s(V_s(t))\le C_1\|U_s(t)\|^2_{L^2(\Omega)}+C(1-s)^2\|u(t)\|^2_{H^3(\Omega)},
\end{equation*}
where $C_1:=C_\pi+1$. Since $V_s=U_s$ in $\Om$, Lemma~\ref{lem:ehrling} applied to $V_s(t)\in H^s(\qo)$ with $\delta:=1/(2C_1)$ gives $s_\delta\in(0,1)$ such that, for every $s\in(s_\delta,1)$, $C_1\|U_s\|^2_{L^2(\Omega)}\le\frac12\mathcal B_s(V_s)+C\|U_s\|^2_*$. Setting $s_2:=\max\{s_1,s_*,\frac{1+s_\delta}2\}$, with $s_*$ as in Proposition~\ref{prop:nonloc_poinc}, we have that, for $s\in[s_2,1)$,
\begin{equation}
\frac12\frac{d}{dt}\|U_s(t)\|^2_*+\frac12\mathcal B_s(V_s(t))\le C\|U_s(t)\|^2_*+C(1-s)^2\|u(t)\|^2_{H^3(\Omega)}\quad\text{for a.e.\ }t\in(0,T).
\label{eq:gronwall-ready}
\end{equation}
Now, the function $\|U_s(\cdot)\|^2_*$ is absolutely continuous, and $\|U_s(0)\|^2_*=0$. Integrating~\eqref{eq:gronwall-ready} over $(0,t)$ gives
\[
\|U_s(t)\|^2_*+\int_0^t\mathcal B_s(V_s(\tau))\,d\tau\le2C\int_0^t\|U_s(\tau)\|^2_*\,d\tau+2C(1-s)^2\int_0^t\|u(\tau)\|^2_{H^3(\Omega)}\,d\tau.
\]
Since $\mathcal B_s(V_s)\geq 0$, we can apply Grönwall's inequality in integral form (cf.\ \cite[Appendix B.2]{EVA_2010}) to obtain
\[
    \|U_s(t)\|^2_*+\int_0^t\mathcal B_s(V_s(\tau))\,d\tau\le C\,e^{2CT}(1-s)^2\|u\|^2_{L^2(0,T;H^3(\Omega))}
\] 
for every $t\in[0,T]$. Taking the supremum over $t$ proves~\eqref{eq:rate}. The bound in $C([0,T];[H^1(\Om)]')$ follows from the equivalence of $\|\cdot\|_*$ and $\|\cdot\|_{[H^1(\Omega)]'}$ on $[H^1(\Om)]'_\perp$.

It remains to prove \eqref{eq:rate-ubar}. By Remark \ref{rem:neumann-orth}, 
\begin{equation*}
    \mathcal B_s(u_s-\bar u)=\mathcal B_s(V_s)+\mathcal B_s(e_s), \quad \mathcal B_s(e_s)=\int_{\Om^c}\mathcal N_s\bar u\,e_s\,dy.
\end{equation*}
On $\Om^c\cap B_R$, the Cauchy--Schwarz inequality, Proposition~\ref{prop:Ns-L2}, Lemma~\ref{lem:Ps-L2} and \eqref{est:sob_ext} give
\begin{equation*}
    \begin{split}
        \int_{\Om^c\cap B_R}|\mathcal N_s\bar u|\,|e_s|\,dy &\leq \norm{\mathcal{N}_s \bar u}_{L^2(\Omega^c \cap B_R)} \norm{e_s}_{L^2(\Omega^c \cap B_R)}\\
        &\leq C(1-s)\|u\|_{H^3(\Om)}\left(\norm{u}_{H^3(\Om)} + \norm{P_s u}_{L^2(\Omega^c \cap B_R)} \right) \\
        &\le C(1-s)\|u\|^2_{H^3(\Om)}.
    \end{split}
\end{equation*}
On $\Om^c\setminus B_R$, as $\bar u =0$, we have $e_s=-P_su$ and the bounds used in the proof of \eqref{eq:bd-new} give 
\begin{equation*}
    \int_{\Om^c\setminus B_R}|\mathcal N_s\bar u|\,|e_s|\,dy\le C(1-s)\|u\|^2_{L^1(\Om)}.
\end{equation*} 
Hence $\mathcal B_s(e_s(t))\le C(1-s)\|u(t)\|^2_{H^3(\Om)}$ for a.e.\ $t \in (0,T)$, and \eqref{eq:rate-ubar} follows from \eqref{eq:rate} after integration in time. \hfill$\square$

\begin{remark}
\label{rem:sharp-ubar}
The order $1-s$ in \eqref{eq:rate-ubar} is due to the choice of the extension $\bar u$, and not to the error $u_s-u$. Indeed, $\mathcal B_s(u_s-\bar u)\ge\mathcal B_s(e_s)$ and, if $\mu:=m(u_0)\ne0$, then $\mathcal B_s(e_s(t))\ge c(1-s)\mu^2$, with $c>0$ independent of $s$ and $t$. To see this, note that, since $m(u(t))=\mu$ and $u\in L^\infty(0,T;H^1(\Om))$, $|e_s(t)(y)|=|P_su(t)(y)|\ge|\mu|/2$ for $|y|\ge\rho$, with $\rho$ independent of $s$ and $t$. This, together with $m_s(y)\ge c|y|^{-N-2s}$ and Lemma~\ref{lem:CNs}, gives $\mathcal B_s(e_s)=C(N,s)\int_{\Om^c}m_se_s^2\,dy\ge c(1-s)\mu^2$.
\end{remark}

\appendix
\section{The approximating problems}
\label{app:approx}

In this appendix, we collect the estimates on the approximating problems used in Steps 2 and 3 of the proof of Theorem~\ref{thm:main_theorem}. Throughout, $s\in[s_*,1)$ and $\lambda\in(0,\lambda_0]$, where $s_*$ and $\lambda_0$ are fixed after Proposition~\ref{prop:nonloc_poinc} and Lemma~\ref{lem:growth-FlambdaDGL24}, respectively. The symbol $C$ denotes a positive constant independent of $\lambda$ and $s$, whose value may change from line to line.

Let $\gamma^{\lambda}$ be the Yosida approximation of $\gamma$ introduced in Definition~\ref{def:yosida}. We consider the corresponding approximating nonlocal Cahn--Hilliard system (cf.\ \cite[Theorem 4.5]{DAV_GAV_LOM_2024})
   \begin{equation} \label{approx_eq_1}
        \partial_t u^{\lambda}_s-\Delta w^{\lambda}_s = 0 \quad \text{in } [H^1(\Omega)]',
    \end{equation}
    \begin{equation} \label{approx_eq_2}
        w^{\lambda}_s = \mathcal L_{J_s} u^{\lambda}_s + \gamma^{\lambda}(u^{\lambda}_s) + \pi (u^{\lambda}_s) \quad \text{in } [H^s(\qo)]',
    \end{equation}
for a.e.\ $t \in (0,T)$, with initial condition $u^{\lambda}_s(0)=u_0$ a.e.\ in $\Omega$. Its weak formulation reads
    \begin{equation} \label{approx_weak_eq_1}
     \int_0^T \braket{\partial_t \uls (t),v}_{[H^1(\Omega)]'} \varphi(t)\, dt + \int_0^T \left( \int_{\Omega} \nabla \wls(t) \cdot \nabla v \ dx \right) \varphi(t)\, dt =0,
    \end{equation}
    \begin{equation} \label{approx_weak_eq_2}
    \begin{split}
        \int_0^T  \left(\int_{\Omega} \wls(t)\, v\,dx\right) \varphi(t)\, dt = \int_0^T  \mathcal B_{J_s}(\uls(t),v)\, \varphi(t)\, dt \\
        +\int_0^T \left(\int_{\Omega} \big(\gamma^{\lambda}(\uls(t))+ \pi(\uls(t))\big)v\,dx\right) \varphi(t)\, dt,
    \end{split}
    \end{equation}
for every $v \in H^1(\R^N)$ and $\varphi \in L^2(0,T)$. As in Remark~\ref{rem:weak-form}, \eqref{approx_weak_eq_2} holds for every $v\in H^s(\qo)$, and
\begin{equation}
\label{eq:mean-lambda}
    m(\uls(t))=m(u_0)\quad\text{for every }t\in[0,T].
\end{equation}

\begin{remark}[Well-posedness of the approximating problems]
\label{rem:approx-wellposed}
By Lemma~\ref{lemma:yosida}, $\Gamma_\lambda$ is a convex function of class $C^1$, with $\Gamma_\lambda(0)=0$, and its derivative $\gamma^\lambda$ is single-valued, monotone and Lipschitz continuous, with $D(\gamma^\lambda)=\R$. Moreover, by Lemma~\ref{lem:growth-FlambdaDGL24}, $F_\lambda=\Gamma_\lambda+\Pi$ satisfies \eqref{grow_cond} with $a_1'$ and $a_2'$ in place of $a_1$ and $a_2$, and the assumptions on $u_0$ of Section~\ref{subsec:assumption-potential} hold with $\Gamma_\lambda$ in place of $\Gamma$, since $\Gamma_\lambda(u_0)\le\Gamma(u_0)$ and $\mathrm{int}\,D(\gamma^\lambda)=\R$. Therefore, the well-posedness of \eqref{approx_eq_1}--\eqref{approx_eq_2} can be proved as for the original problem \eqref{main_prob}. Namely, Proposition~\ref{prop:wellposed-s}, applied with $F_\lambda$ in place of $F$, yields a weak solution $(\uls,\wls)$, which satisfies the energy estimate
\begin{equation}
\label{eq:estimate-lambda}
    \frac{1}{2} \int_0^t \Vert \nabla\wls(\tau) \Vert^2_{L^2(\Omega)}\, d\tau + \mathcal{E}^\lambda_s(\uls(t)) \leq \mathcal{E}^\lambda_s(\tilde {u}_0)\le\mathcal E_s(\tilde u_0) \quad \text{for every } t \in [0,T],
\end{equation}
where the last inequality follows from Lemma~\ref{lemma:yosida}. This solution is unique. Indeed, $\uls$ is unique by \cite[Theorem 4.5]{DAV_GAV_LOM_2024}, and the argument in the proof of Lemma~\ref{lem:uniq-nonlocal} shows that the difference of two chemical potentials coincides with the difference of the corresponding values of $\gamma^\lambda(\uls)$, which vanishes since $\gamma^\lambda$ is single-valued.
\end{remark}

\begin{lemma}
\label{lem:app-energy}
The following estimate holds:
\begin{equation}
\label{eq:app-energy}
\begin{split}
    \sup_{t\in[0,T]}\mathcal B_{J_s}(\uls(t)) &+\sup_{t\in[0,T]}\Vert\uls(t)\Vert^2_{L^2(\Omega)}+\Vert\partial_t\uls\Vert^2_{L^2(0,T;[H^1(\Omega)]')} \\
    &+\int_0^T\Vert\wls(t)-m(\wls(t))\Vert^2_{H^1(\Omega)}\,dt\le C,
\end{split}
\end{equation}
where $C>0$ is independent of $\lambda$ and $s$.
\end{lemma}
\begin{proof}
The argument of Step 1 of the proof of Theorem~\ref{thm:main_theorem} applies verbatim, with $(u_s,w_s)$, $F$, $\mathcal E_s$, $a_1$, \eqref{eq:estimate3dgl}, \eqref{grow_cond} and \eqref{mean_u_0} replaced by $(\uls,\wls)$, $F_\lambda$, $\mathcal E^\lambda_s$, $a_1'$, \eqref{eq:estimate-lambda}, Lemma~\ref{lem:growth-FlambdaDGL24} and \eqref{eq:mean-lambda}, respectively. Note that the bound $\mathcal E_s(\tilde u_0)\le C$ obtained there does not depend on $\lambda$.
\end{proof}

\begin{lemma}
\label{lem:app-L1}
    The following estimate holds true:
    \begin{equation}
    \label{eq:app-L1}
        \norm{\gamma^{\lambda}(\uls)}_{L^2(0,T;L^1(\Om))}^2 +\Vert\wls\Vert^2_{L^2(0,T;H^1(\Omega))}\leq C,
    \end{equation}
    where $C>0$ is independent of $\lambda$ and $s$.
\end{lemma}
\begin{proof}
    Following the argument in \cite[Section 4.2]{DAV_SCA_TRU_2021}, we test \eqref{approx_weak_eq_1} with $\mathcal{F}(\uls(t)-m(u_0))$ and \eqref{approx_weak_eq_2} with $-(\uls(t)-m(u_0))$. Adding the resulting identities we get, for a.e.\ $t\in(0,T)$,
    \begin{equation} \label{mean_sum_lambda}
        \begin{split}
            &\braket{\partial_t \uls, \mathcal{F}(\uls-m(u_0))}_{[H^1(\Omega)]'} + \int_{\Omega} \nabla \wls \cdot \nabla \mathcal{F}(\uls-m(u_0))\, dx - \int_{\Omega} \wls (\uls-m(u_0))\, dx \\
            &\quad + \mathcal B_{J_s}(\uls,\uls - m(u_0)) + \int_{\Omega} \gamma^{\lambda}(\uls) (\uls-m(u_0))\,dx + \int_{\Omega} \pi(\uls)(\uls-m(u_0))\,dx=0.
        \end{split}
    \end{equation}
    By \eqref{def:inv_Lap},
    \begin{equation*}
        \int_{\Omega} \nabla \wls \cdot \nabla \mathcal{F}(\uls-m(u_0))\, dx - \int_{\Omega} \wls (\uls-m(u_0))\, dx =0.
    \end{equation*}
    Since $m(u_0)\in\mathrm{int}\,D(\gamma)$, \cite[p. 984]{COL_GIL_SPR_2014} yields the existence of two constants $C_1,C_2 >0$, independent of $\lambda$, such that $\gamma^\lambda(r)(r-m(u_0))\ge C_1|\gamma^\lambda(r)|-C_2|r-m(u_0)|-C_2$ for every $r\in\R$. Hence, by Lemma~\ref{lem:app-energy},
    \begin{equation*}
        \int_{\Omega} \gamma^{\lambda} (\uls)(\uls-m(u_0))\, dx \geq C_1 \int_{\Omega} \abs{\gamma^{\lambda}(\uls)}\, dx - C.
    \end{equation*}
    Then, \eqref{mean_sum_lambda} gives, for a.e.\ $t\in(0,T)$,
    \begin{equation*}
        \begin{split}
        \int_{\Omega} \abs{\gamma^{\lambda} (\uls)}\, dx &\leq C \abs{\braket{\partial_t \uls, \mathcal{F}(\uls-m(u_0))}_{[H^1(\Omega)]'} } + C\abs{ \mathcal B_{J_s}(\uls,\uls - m(u_0)) }\\
        &\quad + C\abs{\int_{\Omega} \pi(\uls)(\uls-m(u_0))\,dx} + C.
        \end{split}
    \end{equation*}
    We estimate the three terms on the right-hand side separately. By the properties of $\mathcal{F}$,
    \begin{equation*}
        \Vert \mathcal{F}(\uls-m(u_0)) \Vert_{H^1(\Omega)}^2 \leq C \Vert \nabla \mathcal{F}(\uls-m(u_0)) \Vert_{L^2(\Omega)}^2  \leq C \Vert \uls -m(u_0) \Vert_{L^2(\Omega)}^2,
    \end{equation*}
    so that, by Lemma~\ref{lem:app-energy},
    \begin{equation*}
        \abs{\braket{\partial_t \uls, \mathcal{F}(\uls-m(u_0))}_{[H^1(\Omega)]'} } \leq \Vert \partial_t \uls \Vert_{[H^1(\Omega)]'} \Vert \mathcal{F}(\uls-m(u_0)) \Vert_{H^1(\Omega)} \leq C \Vert \partial_t \uls \Vert_{[H^1(\Omega)]'}.
    \end{equation*}
    Since $\mathcal B_{J_s}$ vanishes on constants, Lemma~\ref{lem:app-energy} gives
    \begin{equation*}
        \mathcal B_{J_s}(\uls, \uls-m(u_0)) = \mathcal B_{J_s}(\uls) \leq C.
    \end{equation*}
    Finally, $\int_\Omega(\uls-m(u_0))\,dx=0$ by \eqref{eq:mean-lambda}, and $\mathcal B_{J_s}(\pi(\uls))\le C_\pi^2\mathcal B_{J_s}(\uls)$ by the Lipschitz continuity of $\pi$. Hence, the Poincaré inequality \eqref{eq:poinc-general} applied to $\pi(\uls)$ and to $\uls$, gives
    \begin{equation*}
        \begin{split}
            \abs{\int_{\Omega} \pi(\uls)(\uls-m(u_0))\,dx} &= \abs{\int_{\Omega} \big(\pi(\uls)-m(\pi(\uls))\big)(\uls-m(u_0))\,dx}\\
            &\leq \frac{1}{2} \Vert \pi(\uls)-m(\pi(\uls)) \Vert^2_{L^2(\Omega)} + \frac{1}{2} \Vert \uls-m(\uls) \Vert^2_{L^2(\Omega)} \\
            &\leq C\, \mathcal B_{J_s}(\pi(\uls)) + C\, \mathcal B_{J_s}(\uls) \leq C\, \mathcal B_{J_s}(\uls) \leq C.
        \end{split}
    \end{equation*}
    Squaring, integrating in time and using the bound on $\partial_t\uls$ of Lemma~\ref{lem:app-energy}, we obtain
    \begin{equation*}
        \Vert \gamma^{\lambda}(\uls)\Vert^2_{L^2(0,T;L^1(\Omega))} \leq C.
    \end{equation*}
    It remains to estimate $\wls$. Taking $v=1$ in \eqref{approx_weak_eq_2}, we get $m(\wls(t))=m(\gamma^\lambda(\uls(t)))+m(\pi(\uls(t)))$ for a.e.\ $t\in(0,T)$. As in Step 2 of the proof of Theorem~\ref{thm:main_theorem}, Jensen's inequality, the Lipschitz continuity of $\pi$, Lemma~\ref{lem:app-energy} and the previous estimate show that $m(\wls)$ is bounded in $L^2(0,T)$, and the bound on $\wls$ in \eqref{eq:app-L1} follows from Lemma~\ref{lem:app-energy}.
\end{proof}

\begin{lemma}
\label{lem:app-L2}
    There exists a constant $C>0$, independent of $\lambda$ and $s$, such that
    \begin{equation}
    \label{eq:app-L2}
        \norm{\gamma^{\lambda}(\uls)}_{L^2(0,T;L^2(\Om))}^2 \leq C.
    \end{equation}
\end{lemma}

\begin{proof}
    Since $\gamma^{\lambda}(0)=0$ and $\gamma^{\lambda}$ is Lipschitz continuous with constant $1/\lambda$,
    \begin{equation*}
        \mathcal B_{J_s}\big(\gamma^{\lambda}(\uls(t))\big) \leq \lambda^{-2}\,\mathcal B_{J_s}(\uls(t)),
    \end{equation*}
    so that $\gamma^{\lambda}(\uls(t)) \in H^s(\qo)$ for a.e.\ $t\in (0,T)$. Thus, it can be used as a test function in \eqref{approx_weak_eq_2}, and, integrating in time, we obtain
    \begin{equation*}
            \int_0^T \int_{\Omega} (\wls - \pi(\uls))\gamma^{\lambda}(\uls)\, dx\, dt = \int_0^T \int_{\Omega} \abs{\gamma^{\lambda} (\uls)}^2dx\, dt + \int_0^T \mathcal B_{J_s}\big(\uls,\gamma^{\lambda}(\uls)\big)\, dt.
    \end{equation*}
    Since $\gamma^{\lambda}$ is monotone and $J_s\ge0$, the integrand $\frac12(\uls(x)-\uls(y))(\gl(\uls(x))-\gl(\uls(y)))J_s(x,y)$ of $\mathcal B_{J_s}(\uls,\gamma^{\lambda}(\uls))$ is nonnegative, and so is the last term. On the other hand, by Young's inequality,
    \begin{equation*}
        \begin{split}
            & \int_0^T \int_{\Omega} (\wls - \pi(\uls))\gamma^{\lambda}(\uls)\,dx\,dt \leq \frac{1}{2} \int_0^T \int_{\Omega} \abs{\wls - \pi(\uls)}^2\,dx\,dt + \frac{1}{2} \int_0^T \int_{\Omega} \abs{\gamma^{\lambda}(\uls)}^2\,dx\,dt \\
            & \quad \leq \int_0^T \int_{\Omega} \abs{\wls}^2\,dx\,dt + \int_0^T \int_{\Omega} \abs{ \pi(\uls)}^2\,dx\,dt + \frac{1}{2} \int_0^T \int_{\Omega} \abs{\gamma^{\lambda}(\uls)}^2\,dx\,dt.
        \end{split}
    \end{equation*}
    By Lemma~\ref{lem:app-L1}, the Lipschitz continuity of $\pi$ and Lemma~\ref{lem:app-energy}, we deduce \eqref{eq:app-L2}.
\end{proof}

\section{Proof of the compactness result} \label{app:proof_comp}
This appendix is devoted to the proof of Proposition~\ref{prop:key_tool}.
For an open set $\mathcal O\subseteq\Om$, $s\in(0,1)$ and $w,v\in L^2(\mathcal O)$, we set
\[
\mathcal B^{\mathcal O}_{J_s}(w,v):=\frac12\iint_{\mathcal O\times\mathcal O}\bigl(w(x)-w(y)\bigr)\bigl(v(x)-v(y)\bigr)J_s(x,y)\,dx\,dy,
\qquad\mathcal B^{\mathcal O}_{J_s}(w):=\mathcal B^{\mathcal O}_{J_s}(w,w),
\]
whenever the integrals are finite. By \ref{K1}, $\mathcal B^{\mathcal O}_{J_s}$ is a symmetric and nonnegative bilinear form, so that $\mathcal B^{\mathcal O}_{J_s}(\cdot)^{1/2}$ is a seminorm. Moreover, since
$\mathcal O\times \mathcal O\subseteq\Om\times\Om\subseteq\qo$, we have
\begin{equation*}
\mathcal B^{\mathcal O}_{J_s}(w)\le\BO_{J_s}(w)\le \mathcal{B}_{J_s}(w) \quad\text{for every }w\in H^s(\qo).
\end{equation*}
On the local side, for $w,v\in H^1(\Om)$ we set 
\begin{equation*}
    \BA(w,v):=\int_\Om\A(x)\nabla w\cdot\nabla v \, dx, \quad \BA(w):=\BA(w,w).
\end{equation*}
Furthermore, let $V_n(\Om):=\{w\in L^2(\Om):\BO_{J_{s_n}}(w)<\infty\}$ and $V:=H^1(\Om)$ endowed with the scalar products
\[
(w,v)_{V_n}:=(w,v)_{L^2(\Om)}+\BO_{J_{s_n}}(w,v),\qquad(w,v)_{V}:=(w,v)_{L^2(\Om)}+\BA(w,v).
\]
By \ref{K2}, $V_n$ coincides with the fractional Sobolev space $H^{s_n}(\Om)$, with an equivalent norm, and the norm of $V$ is equivalent to the standard norm of
$H^1(\Om)$; hence $V_n$ and $V$ are separable Hilbert spaces.
\begin{remark}
By \cite[Theorem 5.69]{FOG_2020}, $\lim_{n\to\infty}\BO_{J_{s_n}}(v)=\BA(v)$, and hence $\|v\|_{V_n}\to\|v\|_V$, for every $v\in V$. Since $V\subset V_n$, this means that $(V_n)_n$ converges to $V$ in the sense of Kuwae and Shioya \cite{KUW_SHI_2003}, with $V$ itself as dense subspace and the inclusions $V\hookrightarrow V_n$ as identification maps (see also \cite[Definition 5.54 and Corollary 5.70]{FOG_2020}).
\end{remark}

\begin{remark}
    We shall exploit some results of \cite{FOG_2020}, whose assumptions are satisfied in our setting. Indeed, let $\kappa_s:=\int_{\R^N}(1\wedge|h|^2)\,\nu_s(h)\,dh$ and $\tilde\nu_s:=\nu_s/\kappa_s$. A computation in polar coordinates and Lemma~\ref{lem:CNs} give $|\mathbb S^{N-1}|/(2c_N)\le\kappa_s\le c_N|\mathbb S^{N-1}|$ for every $s\in\left[\frac12,1\right)$, and the kernels $\tilde\nu_s$ satisfy \cite[(5.45)]{FOG_2020}. Hence, by \ref{K2}, the kernels $J_s$ satisfy the assumptions (E) and (L) of \cite[Section~5.7]{FOG_2020}.
\end{remark}

The next lemma is a variant of a liminf inequality due to Foghem, Kassmann
and Voigt \cite[Lemma~3.6]{FOG_KAS_VOI_2020}, proved there for translation-invariant kernels. In our setting, translation invariance is replaced by the
uniform continuity assumption \ref{K4}, which allows the limit matrix
$\mathbb A$ to depend on $x$.
\begin{lemma} \label{lem:app_B}
Assume \ref{K1}--\ref{K4}. Let $\{s_n\}_n \subset (0,1)$ be such that $s_n\to1^-$ and let $\{w_n\}_n\subset L^2(\Om)$ be a sequence converging in $L^2(\Om)$ to some $w\in H^1(\Om)$. Then
\begin{equation*}
    \BA(w)\le L:=\liminf_{n\to\infty}\BO_{J_{s_n}}(w_n).
\end{equation*}
\end{lemma}

\begin{proof}
Without loss of generality, we may assume that $L<\infty$, that $s_n\ge\frac12$ for every $n$ and, passing to a subsequence, that $\BO_{J_{s_n}}(w_n)\to L$.

Since $\partial\Om$ is of class $C^2$, there exists $\delta_0>0$ such that, for every $\delta\in(0,\delta_0)$,
the set
\[
\Om_\delta:=\{x\in\Om:\mathrm{dist}(x,\partial\Om)>\delta\}
\]
is a bounded open set with boundary of class $C^2$ (see \cite[Lemma~14.16]{GIL_TRU_01}); in particular, $\Om_\delta$ is an $H^1$-extension domain. We fix $\delta\in(0,\delta_0)$ and a function $\eta\in C^\infty_c(\R^N)$ such that $\eta\ge0$, $\operatorname{supp}\eta\subseteq B_1$ and $\int_{\R^N}\eta=1$. Then, we set $\eta_\delta(z):=\delta^{-N}\eta(z/\delta)$, denote by
$\tilde w_n$ and $\tilde w$ the extensions of $w_n$ and $w$ by zero outside $\Om$, and define
\[
w^\delta_n:=\tilde w_n*\eta_\delta,\qquad w^\delta:=\tilde w*\eta_\delta .
\]
Now, we take $x,y\in\Om_{\delta}$ with $x \neq y$, and $|z|<\delta$. Thus, $x-z$ and $y-z$ belong to $\Om$, and \ref{K4} together with \ref{K2} yields
\begin{equation} \label{eq:appen_ineq_Jn}
    J_{s_n}(x,y)\le J_{s_n}(x-z,y-z)+\varpi(\delta)\,\nu_{s_n}(x-y)\le\bigl(1+\Lambda \varpi (\delta)\bigr) J_{s_n}(x-z,y-z).
\end{equation}
By Jensen's inequality,
\begin{equation*}
\begin{split}
    (w_n^\delta(x) - w_n^\delta(y))^2 &= \left( \int_{B_{\delta}} (w_n(x-z) - w_n(y-z)) \eta_\delta(z) dz\right)^2 \\
    & \leq \int_{B_{\delta}} (w_n(x-z) - w_n(y-z))^2 \eta_\delta(z) dz.
\end{split}
\end{equation*}
If we multiply both sides by $\frac{1}{2} J_{s_n}(x,y)$ and integrate over $\Omega_\delta \times \Omega_\delta$, by Tonelli's theorem, \eqref{eq:appen_ineq_Jn} and the change of variables $x'=x-z$, $y'=y-z$, we obtain
\begin{equation*}
    \begin{split}
    \mathcal{B}^{\Om_\delta}_{J_{s_n}} (w^{\delta}_n) &= \frac{1}{2} \iint_{\Omega_\delta \times \Omega_\delta} (w^{\delta}_n(x)-w^{\delta}_n(y))^2 J_{s_n}(x,y) dx dy \\
        &\leq\frac{1}{2} \iint_{\Omega_\delta \times \Omega_\delta} \left( \int_{B_\delta} (w_n(x-z) - w_n(y-z))^2 \eta_\delta(z) dz \right) J_{s_n}(x,y) dx dy \\
        &\leq \frac{1}{2} (1+\Lambda\varpi(\delta))\int_{B_\delta} \left( \iint_{\Omega_\delta \times \Omega_\delta} (w_n(x-z) - w_n(y-z))^2 J_{s_n}(x-z,y-z) dx dy \right)  \eta_\delta(z) dz \\
        &\leq \frac{1}{2} (1+\Lambda\varpi(\delta)) \int_{B_\delta} \left( \iint_{\Omega \times \Omega} (w_n(x') - w_n(y'))^2 J_{s_n}(x',y') dx' dy' \right)  \eta_\delta(z) dz \\
        &\leq (1+\Lambda\varpi(\delta)) \BO_{J_{s_n}}(w_n),
    \end{split}
\end{equation*}
so that
\begin{equation}\label{eq:jensen}
\mathcal{B}_{J_{s_n}}^{\Omega_{\delta}}(w_n^\delta)\le\bigl(1+\Lambda\varpi(\delta)\bigr)\,\BO_{J_{s_n}}(w_n).
\end{equation}
Since $w_n^\delta-w^\delta=(\tilde w_n- \tilde w)*\eta_\delta$, Young's
inequality gives
\[
\|w_n^\delta-w^\delta\|^2_{H^1(\R^N)}\le C
\bigl(1+\|\nabla\eta_\delta\|^2_{L^1(\R^N)}\bigr)\|w_n-w\|^2_{L^2(\Om)}\to0.
\]
The triangle inequality for the seminorm $(\BD_{J_{s_n}})^{1/2}$, the fact that $ \Omega_{\delta}\times \Omega_{\delta}\subset\qo$ and \eqref{eq:B-H1} yield
\begin{equation*}
    \begin{split}
        \Bigl|\BD_{J_{s_n}}(w_n^\delta)^{1/2}-\BD_{J_{s_n}}(w^\delta)^{1/2}\Bigr| \le
\BD_{J_{s_n}}(w_n^\delta-w^\delta)^{1/2}\le\Lambda^{1/2}\|w_n^\delta-w^\delta\|_{H^1(\R^N)} \to0.
    \end{split}
\end{equation*}
On the other hand, \cite[Theorem 5.69]{FOG_2020}, applied with $D= \Omega_{\delta}$ and $u=w^\delta$ gives
\[
\lim_{n\to\infty}\BD_{J_{s_n}}(w^\delta)=\int_{ \Omega_{\delta}}\A\nabla w^\delta\cdot\nabla w^\delta dx.
\]
Therefore $\BD_{J_{s_n}}(w_n^\delta)$ has the same limit, and \eqref{eq:jensen} implies
\begin{equation} \label{eq:app_delta}
    \int_{ \Omega_{\delta}}\A\nabla w^\delta\cdot\nabla w^\delta d x\le\bigl(1+\Lambda \varpi(\delta)\bigr)L.
\end{equation}
Since $w\in H^1(\Om)$, we have $\nabla w^\delta=\widetilde{\nabla w}*\eta_\delta$ in $\Om_\delta$, where $\widetilde{\nabla w}$ is the extension of $\nabla w$ by zero outside $\Om$. Hence
\[
\|\nabla w^\delta-\nabla w\|_{L^2(\Om_\delta)}
\le\|\widetilde{\nabla w}*\eta_\delta-\widetilde{\nabla w}\|_{L^2(\R^N)}\longrightarrow0 \quad\text{as }\delta\to0^+ .
\]
From the boundedness of $\A$, it follows that
\begin{equation*}
    \int_{\Om_\delta}\A\nabla w^\delta\cdot\nabla w^\delta\,dx-\int_{\Om_\delta}\A\nabla w\cdot\nabla w\,dx\to0,
\end{equation*}
while the monotone convergence theorem gives 
\begin{equation*}
    \int_{\Om_\delta}\A\nabla w\cdot\nabla w\,dx\to\BA(w).
\end{equation*}
Therefore, since $\varpi(\delta)\to0$ as $\delta \to 0$, passing to the limit in \eqref{eq:app_delta} we conclude that $\BA(w)\le L$.
\end{proof}

We can now turn to the proof of Proposition~\ref{prop:key_tool}.
\begin{proof}
Again, we may assume $s_n\ge\frac12$ and we notice that \cite[Theorem 5.69]{FOG_2020} gives
\begin{equation}\label{eq:fixed}
\lim_{n\to\infty}\BO_{J_{s_n}}(v)=\BA(v) \quad\text{for every }v\in H^1(\Om).
\end{equation}

\emph{Step 1.}  
By assumption, $\sup_n\|u_n\|_{V_n}<\infty$, thus \cite[Lemmas 2.2 and 2.3]{KUW_SHI_2003} give a function $u^*\in H^1(\Om)$ such that, up to a subsequence,
\begin{equation}\label{eq:KS}
\lim_{n\to\infty}(u_n,v)_{V_n}=(u^*,v)_{V} \quad\text{for every }v\in V.
\end{equation}
Moreover, by \ref{K2} and since $\Om\times\Om\subset\qo$, 
\begin{equation*}
    \iint_{\Om\times\Om}|u_n(x)-u_n(y)|^2
\nu_{s_n}(x-y) d x d y\le2\Lambda \mathcal{B}_{J_{s_n}}(u_n)\le C.
\end{equation*}
Hence, by \cite[Theorem 1.2]{PON_2004}, up to a further subsequence, $u_n\to u$ strongly in $L^2(\Om)$ for some $u\in H^1(\Om)$.
This proves (i).

\emph{Step 2.} Fix $v\in H^1(\Om)$. By \eqref{eq:KS} and Step 1, the limit $\ell(v):=\lim_n\BO_{J_{s_n}}(u_n,v)$ exists and
\begin{equation} \label{eq:ell}
    \begin{split}
        \ell(v)&= \lim_n \left[ (u_n,v)_{V_n}- (u_n,v)_{L^2(\Om)} \right] =  (u^*,v)_{V}- (u,v)_{L^2(\Om)}\\
        &= (u^*,v)_{L^2(\Om)} + \BA(u^*,v) - (u,v)_{L^2(\Om)}=(u^*-u,v)_{L^2(\Om)}+\BA(u^*,v).
    \end{split}
\end{equation}
Along a further subsequence, $\BO_{J_{s_n}}(u_n)\to M$. For every $t\in\R$ we have $u_n+tv\to u+tv$ in $L^2(\Om)$ with $u+tv\in H^1(\Om)$, and, by \eqref{eq:fixed},
\begin{equation*}
    \BO_{J_{s_n}}(u_n) + 2t \BO_{J_{s_n}}(u_n,v)+ t^2 \BO_{J_{s_n}}(v) = \BO_{J_{s_n}}(u_n+tv)\to M+2t\ell(v)+t^2\BA(v).
\end{equation*}
Then, Lemma \ref{lem:app_B} gives 
\begin{equation*}
    \BA(u) + 2t \BA(u,v)+ t^2 \BA (v) = \BA(u+tv) \le \liminf_{n \to \infty} \BO_{J_{s_n}}(u_n+tv) = M+2t\ell(v)+t^2\BA(v),
\end{equation*}
that is,
\begin{equation*}
    2t\,(\BA(u,v)-\ell(v))\le M-\BA(u) \quad \text{for every $t\in\R$}.
\end{equation*}
Since the right-hand side does not depend on $t$, we infer that $\ell(v)=\BA(u,v)$, and \eqref{eq:ell} becomes $(u^*-u,v)_V=0$. 
The arbitrariness of $v\in H^1(\Om)$ allows us to conclude that $u^*=u$.

\emph{Step 3.} Let $v\in H^1(\R^N)$. By \eqref{eq:KS}, Step 1 and Step 2,
$\BO_{J_{s_n}}(u_n,v)\to\BA(u,v)$. The Cauchy--Schwarz inequality, together with \ref{K1} and \ref{K2}, yields
\begin{equation*}
    \begin{split}
        \abs{\mathcal{B}_{J_{s_n}}(u_n,v)-\BO_{J_{s_n}}(u_n,v)}&= \abs{\iint_{\Om\times\Om^c}\bigl(u_n(x)-u_n(y)\bigr)\bigl(v(x)-v(y)\bigr) J_{s_n}(x,y) d x d y }\\
        & \leq \mathcal{B}_{J_{s_n}}(u_n)^{1/2}\Bigl(\Lambda\iint_{\Om\times\Om^c}\bigl(v(x)-v(y)\bigr)^2\nu_{s_n}(x-y) d x d y\Bigr)^{1/2}.
    \end{split}
\end{equation*}
Since $\mathcal{B}_{J_{s_n}}(u_n)$ is bounded, the right-hand side tends to zero by \cite[Theorem 5.25]{FOG_2020}. This proves (ii).
\end{proof}

\section*{Acknowledgments}
The authors are deeply grateful to Professor Elisa Davoli for first suggesting this problem and for many fruitful discussions on the subject. The authors would also like to thank Guy Foghem for his valuable insights on his previous work. B.B. is a member of the Gruppo Nazionale per l'Analisi Matematica, la Probabilità e le loro Applicazioni (GNAMPA) of the Istituto Nazionale di Alta Matematica (INdAM) and this research is part of the activities of "Dipartimento di Eccellenza 2023-2027" of Università degli Studi di Milano. B.B. also acknowledges the financial support received from the Erwin Schrödinger International Institute for Mathematics and Physics (ESI), Vienna, as a Junior Research Fellow. The work of A.F. was supported by the Austrian Science Fund (FWF) through project 10.55776/Y1292. For open access purposes, the authors have applied a CC BY public copyright license to any accepted manuscript version arising from this submission.

\section*{Declarations}
During the preparation of this work, the authors used Claude (Opus 5.5, Anthropic) to improve the readability and clarity of the language. It was also used to investigate existing literature on the subject and to check bibliographic references. The tool assisted with the proof of Proposition \ref{prop:key_tool} and Lemma \ref{lem:app_B}. During a revision of the first draft of the manuscript the same model suggested to use the extension $P_sv$ to improve the estimate on the boundary term and the estimate of Lemma \ref{lem:Ps-L2}. The authors checked all arguments in detail, reviewed and edited the content as needed, and take full responsibility for the content of the article.

\printbibliography[
heading=bibintoc,
title={References} 
] 

\vspace{3em}
{\footnotesize\setlength{\parindent}{0pt}\setlength{\parskip}{\medskipamount}
\textsc{B.~Balzarotti}, Dipartimento di Matematica, Università degli Studi di Milano, Via Saldini~50, 20133 Milan, Italy. E-mail: \href{mailto:beatrice.balzarotti@unimi.it}{\texttt{beatrice.balzarotti@unimi.it}}.

\textsc{A.~Fanizza}, Institute of Analysis and Scientific Computing, TU Wien, Wiedner Hauptstraße~8--10, 1040 Vienna, Austria. E-mail: \href{mailto:alberto.fanizza@asc.tuwien.ac.at}{\texttt{alberto.fanizza@asc.tuwien.ac.at}}.
\par}

\end{document}